\documentclass[11pt,a4paper]{article}

\usepackage[T1]{fontenc}
\usepackage[utf8]{inputenc}
\usepackage{lmodern}
\usepackage[a4paper,margin=27mm,headheight=14pt]{geometry}
\usepackage{amsmath,amssymb,amsthm,mathrsfs,mathtools}
\usepackage{array,booktabs,longtable}
\usepackage[dvipsnames]{xcolor}
\usepackage{tikz-cd}
\usepackage{microtype}
\usepackage{enumitem}
\usepackage{needspace}
\usepackage{hyperref}
\usepackage[nameinlink,noabbrev,capitalise]{cleveref}
\hypersetup{
  colorlinks=true,
  linkcolor=blue,
  citecolor=green,
  urlcolor=red,
  pdftitle={On the rational simple connectedness of horospherical varieties},
  pdfauthor={Junhui Zhu},
  pdfsubject={Equivariant structures, reordered preliminaries, and expanded conic proof, 2026-10-06},
  bookmarksnumbered=true
}
\setlist{topsep=5pt,itemsep=3pt,parsep=0pt}
\allowdisplaybreaks[2]

\newtheorem{theorem}{Theorem}[section]
\newtheorem{proposition}[theorem]{Proposition}
\newtheorem{lemma}[theorem]{Lemma}
\newtheorem{corollary}[theorem]{Corollary}
\theoremstyle{definition}
\newtheorem{definition}[theorem]{Definition}
\newtheorem{example}[theorem]{Example}
\theoremstyle{remark}
\newtheorem{remark}[theorem]{Remark}
\numberwithin{equation}{section}

\AddToHook{env/theorem/before}{\Needspace{4\baselineskip}}
\AddToHook{env/proposition/before}{\Needspace{4\baselineskip}}
\AddToHook{env/lemma/before}{\Needspace{4\baselineskip}}
\AddToHook{env/corollary/before}{\Needspace{4\baselineskip}}
\AddToHook{env/definition/before}{\Needspace{4\baselineskip}}
\AddToHook{env/example/before}{\Needspace{4\baselineskip}}
\AddToHook{env/remark/before}{\Needspace{4\baselineskip}}

\DeclareMathOperator{\Hom}{Hom}
\DeclareMathOperator{\Aut}{Aut}
\DeclareMathOperator{\Pic}{Pic}
\DeclareMathOperator{\Tot}{Tot}

\DeclareMathOperator{\rk}{rk}
\DeclareMathOperator{\wt}{wt}
\DeclareMathOperator{\ev}{ev}

\DeclareMathOperator{\coker}{coker}

\title{On the rational simple connectedness of horospherical varieties}
\author{Junhui Zhu}
\date{}

\begin{document}
\maketitle

\begin{abstract}
In this paper we prove that smooth projective horospherical varieties of Picard number 1 are strongly rationally simply connected.
\end{abstract}
\section{Introduction}
Rational connectedness expresses the existence of rational curves
through two general points of a variety. This is an analogue of path connectedness in topology. Rational simple connectedness
asks for a corresponding connectedness property of the spaces of such
curves,which gives an analogue of simple connectedness.  This viewpoint,
developed by de Jong and Starr, connects the geometry of rational curves
with arithmetic questions over function fields. As an application, de Jong, He and Starr proved Serre’s conjecture II over function fields of projective surfaces for semisimple simply connected groups defined over the ground field (see \cite{D1}, Theorem 1.4).

Let $X$ be a smooth projective variety over $\mathbb C$ of Picard
number one, and fix a primitive positive numerical curve class
$\beta_0$. For integers $d\geq 1$ and $m\geq 0$, write
$\overline M_{0,m}(X,d)$ for the Kontsevich  (coarse) moduli space of stable maps
of class $d\beta_0$, with $m$ ordered markings, and let
$M_{0,m}(X,d)$ denote its open locus of maps with smooth domain.
The evaluation morphism is
\[
 \begin{aligned}
 \ev_{d,m}:\overline M_{0,m}(X,d)&\rightarrow X^m,\\
 [f:C\to X;t_1,\ldots,t_m]&\mapsto
 (f(t_1),\ldots,f(t_m)).
 \end{aligned}
\]
We use the standard construction and deformation theory of these spaces
from \cite{FP,Kol96}.

\begin{definition}\label{def:strong-rsc}
For $m\geq 2$, the variety $X$ is \emph{rationally simply
$m$-connected} if there is an integer $d_m$ such that, for every
$d\geq d_m$, there exists an irreducible component
$M\subset\overline M_{0,m}(X,d)$ meets $M_{0,m}(X,d)$ and
$\ev_{d,m}|_M$ is dominant with rationally connected general fibre.
The variety $X$ is \emph{rationally simply connected} if this holds
for $m=2$, and \emph{strongly rationally simply connected} if it holds
for every $m\geq 2$.
\end{definition}
There are few known examples of rationally simply connected varieties:
\begin{enumerate}
\item Rational homogeneous space  with Picard rank 1 (see \cite{BC}, Corollary 3.3).
\item General low degree complete intersections and low degree  weighted complete intersections (see \cite{dJ}, Theorem 1.1, \cite{M20}, Theorem 1.2).
\item Low degree hypersurfaces on Grassmannians and Orthogonal Grassmannians  (see \cite{F}, Theorem 3.21, \cite{G}, Theorem 6.14).
\item A smooth quintic Fano threefold $V_5$ which is a linear section of Grassmannian $Gr(2,5)\subset \mathbb{P}^9$ by $\mathbb{P}^6$ (see \cite{F1}, theorem A).
\end{enumerate}

The goal of this paper is to study strong rational simple connectedness for smooth projective horospherical varieties of Picard number one. 
\begin{definition}
Let $G$ be a connected reductive algebraic group over $\mathbb{C}$.
 A normal variety \( X \) with an action of \( G \) is said to be a \emph{horospherical variety} if \( G \) has an open orbit isomorphic to \( G/H \) for some closed subgroup \( H \) containing a maximal unipotent subgroup $U$.
\end{definition}   
Obviously horospherical varieties are generalizations of  rational homogeneous spaces. In \cite{P1}, Pasquier classified smooth projective
horospherical varieties of Picard number one. So it is convenient for us to consider them case by case. Our main result is the following.

\begin{theorem}\label{thm:main}
Let $X$ be a smooth projective horospherical variety of Picard
number one over $\mathbb C$. There are constants $a_X\geq 1$ and
$b_X\geq 0$ such that, for every $m\geq 2$ and every
$d\geq a_Xm+b_X$, the evaluation morphism
\[
 \ev_{d,m}:M_{d,m}\longrightarrow X^m
\]
on the canonical component is dominant with a rationally connected
general fiber. In particular, $X$ is strongly rationally simply
connected.
\end{theorem}

Here $M_{d,m}$ is the whole Kontsevich space when $X$ is homogeneous.
In the non-homogeneous cases, it is the closure of the locus of maps
with smooth domain whose image lies in the open orbit of the automorphism groups (see \cref{pre:canonical-components}).

The main tool is from \cite{dJ} which is called a (very) twisting surface. A curve $f:C\to X$ with arithmetic genus 0  is called \emph{ free} if $f^*T_X$ is  globally generated and \emph{very free} if $f^*T_X$ is ample. The (very) twisting surfaces are  2 dimensional analogues of the (very) free rational curves. The variety $X$  is rationally connected if there is a very free rational curve on $X$ (see \cite{Kol96},  chapter IV,   Theorem 3.7). Roughly speaking, under certain conditions, a variety $X$ is rationally simply connected if $X$ has enough twisting and very twisting surfaces (see \cref{criterion}).

As applications, rational simple connectedness has some consequences by earlier works. Let $B$ be a smooth projective irreducible curve of genus $g$ and let $K:=\mathbb{C}(B)$ be its function field. 

\paragraph{Weak and analytic approximation.} By a theorem of Hassett (see \cite{Has10}, Theorem 4.7), if for a smooth projective variety $X$ over $K$, $X_{\overline{K}}$ is strongly rationally simply connected, then $X$ satisfies weak approximation. By the Lefschetz principle, it is enough to check that $X_{\mathbb{C}}$ is  strongly rationally simply connected. Hence we get a corollary:

\begin{corollary}
Let $B$ be a smooth projective connected curve and let $K:=\mathbb{C}(B)$ be the function field. Let $X$ be a smooth projective horospherical variety of Picard number one. Then $X_K$ satisfies weak approximation.
\end{corollary}

Benoist and Wittenberg proved an analytic approximation theorem under a
compatible-component version of rational simple connectedness
(see \cite{BW25}, Definition 2.1 and Theorem 1.2).  Their theorem
therefore gives the following consequence.

\begin{corollary}
 Let $X$ be a smooth projective horospherical variety of Picard number one. Let $\Omega\subset B(\mathbb C)$ be an open subset. Every
holomorphic map  $\Omega\to X(\mathbb C)$ can be approximated, in
the compact-open topology, by restrictions of algebraic morphisms
$ B\to X$.
\end{corollary}

\paragraph{R-equivalence.} We say that two $K$-points $x,y\in X(K)$ are $R$-equivalent if there is a morphism $\mathbb{P}_K^1\rightarrow X$ such that $x,y$ belong to the image of $\mathbb{P}_K^1(K)$. By \cite{Pir12}, Theorem 1.4, we get a corollary.
\begin{corollary}
For a smooth projective horospherical variety $X$ of Picard
number one over $\mathbb C$,  $X_K(K)/R$ consists of a single class.
\end{corollary}

\paragraph{Quantum $K$-theory.}In \cite{BCMP16}, the authors proved that if we assume a rational homogeneous space of Picard number 1 is rationally simply 3-connected then its small quantum $K$-theory is finite (see \cite{BCMP16}, Theorem 1). This assumption follows from \cref{thm:main}. This method may also lead to finiteness of quantum $K$-theory of non-homogeneous horospherical varieties of Picard number 1. 

\paragraph{Structure of the paper.}
The paper is organized as follows.
Section 2 recalls the geometry of smooth projective horospherical
varieties of Picard number one, introduces the canonical components
of their spaces of stable maps, and constructs
twisting scrolls and twisting surfaces used in the proof.
In Section 3, we study degree thresholds for evaluation morphisms for two points case and establish an inductive criterion for strong rational simple connectedness by using properties of twisting surfaces in appendix A. We construct the required twisting surfaces in the
homogeneous case, treat the exceptional case $G_2/P_2$ separately,
and combine these results with the vector bundle structure of the
open automorphism orbit to prove the main theorem, with degree
bounds linear in the number of marked points.
Appendix A collects the deformation and gluing results for
twisting surfaces, together with the boundary arguments for
evaluation fibres.
Finally, Appendix B provides additional constructions of very
twisting scrolls in several non-homogeneous cases by lifting
families of lines.

\newpage

\paragraph{Notations and conventions.}
All varieties, schemes, and morphisms are defined over $\mathbb C$.  By a variety we mean a reduced separated scheme of finite type over $\mathbb C$. Let $G$ be a connected reductive algebraic group, let $T\subset B\subset G$ be a maximal torus and a Borel subgroup, and let \(B^{-}\) be the Borel subgroup opposite to \(B\). We write \(U=R_u(B)\) and \(U^{-}=R_u(B^{-})\). Let

\[\mathfrak g=\mathfrak t\oplus\bigoplus_{\alpha\in\Phi}\mathfrak g_\alpha\]
be the root-space decomposition of \(\mathfrak g=\operatorname{Lie}(G)\) with respect to \(T\). We choose the positive roots \(\Phi^{+}\) to be those occurring in \(\operatorname{Lie}(U)\), put \(\Phi^{-}=-\Phi^{+}\), and denote the set of simple roots by $\Delta=\{\alpha_1,\ldots,\alpha_r\}.$

We write \(X^*(T)\) and \(X_*(T)\) for the character and cocharacter lattices, respectively, and
\[\langle\,\cdot\,,\,\cdot\,\rangle:
X^*(T)\times X_*(T)\longrightarrow\mathbb Z\]
for the natural pairing. The simple coroots, fundamental weights, and fundamental coweights are denoted by \(\alpha_i^\vee\), \(\omega_i\), and \(\omega_i^\vee\), respectively; their numbering follows Bourbaki. We denote by \(W=N_G(T)/T\) the Weyl group and by \(w_0\) its longest element. 
For \(\alpha\in\Phi\), \(U_\alpha\) denotes the corresponding root subgroup, and \(G_\alpha\) denotes the rank-one subgroup generated by \(U_\alpha\) and \(U_{-\alpha}\). A parabolic subgroup is called standard if it contains \(B\). We write $P_i=P_{\alpha_i}=P(\omega_i)$ for the maximal standard parabolic corresponding to \(\alpha_i\), equivalently the stabilizer of the highest-weight line in the irreducible \(G\)-module \(V(\omega_i)\). More generally, for a dominant weight \(\lambda\), \(V(\lambda)\) denotes the irreducible \(G\)-module of highest weight \(\lambda\), and \(v_\lambda\in V(\lambda)\) denotes a chosen highest-weight vector. For a \(P\)-module \(V\), we use the convention
\[G\times^P V:=(G\times V)\big/\
(g,v)\sim(gp^{-1},p\cdot v),
\quad p\in P.
\]
If \(\lambda\) is a character of \(P\), set $L_\lambda:=G\times^P\mathbb C_{-\lambda}.$ In particular, $ L_{\omega_i}
   =G\times^{P_i}\mathbb C_{-\omega_i}$ is an ample generator of $\Pic(G/P_i)$
With these conventions, the standard (opposite) Schubert line is
$l=\overline{U_{-\alpha_i}\cdot eP_i}\subset G/P_i.$

Finally, “general” means belonging to a fixed nonempty Zariski-open subset, whereas “very general” means lying outside a countable union of proper closed subsets.

\paragraph{Acknowledgement.} I would like to thank professor Nicolas Perrin, for proposing the problem, for many invaluable suggestions, and for his constant support and encouragement. I would also like to thank professor Michel Brion for checking my article and giving useful suggestions.

\paragraph{AI Disclosure.} The draft of this article was completed in late May 2026. The author utilized free models from DeepSeek and Gemini to generate several charts and diagrams. Grammatical and mathematical errors were corrected primarily based on feedback from the supervisors, with additional editorial suggestions provided by ChatGPT 5.6 Pro.

\newpage
\section{Horospherical geometry and  twisting surfaces}
\subsection{Some properties of horospherical varieties }
From now on we assume $X$ is a smooth projective horospherical variety of Picard number 1. Here we give a classification of such varieties.
\begin{theorem}\label{pre:pasquier}[\cite{P1}, Theorem 0.1]
We have the following alternative:
\begin{enumerate}
\item \( X \) is homogeneous, or  
\item \( X \) is non-homogeneous and its automorphism group is a connected non-reductive linear algebraic group, acting with exactly two orbits.
\end{enumerate}
Moreover in the second case, \( X \) is uniquely determined by its two closed \( G \)-orbits \( Y \) and \( Z \), isomorphic to \( G/P_Y \) and \( G/P_Z \) respectively. Let \( v_Y, v_Z \) be the associated highest weight vectors, then
\[
X = \overline{G \cdot [v_Y + v_Z]} \subset \mathbb{P}(V(\omega_Y) \oplus V(\omega_Z)),
\]
and \( (G, P_Y, P_Z) \) is one of the triples of the following list.
\begin{enumerate}
\item \( (B_m, P(\omega_{m-1}), P(\omega_m)) \) with \( m \geq 3 \)
\item \( (B_3, P(\omega_1), P(\omega_3)) \)
\item \( (C_m, P(\omega_{i+1}), P(\omega_i)) \) with \( m \geq 2 \) and \( i \in \{1, \ldots, m-1\} \)
\item \( (F_4, P(\omega_2), P(\omega_3)) \)
\item \( (G_2, P(\omega_2), P(\omega_1)) \)
\end{enumerate}
All these give smooth projective horospherical varieties of Picard number 1.
\end{theorem}

For a non-homogeneous $X$ in \cref{pre:pasquier}, set
\[
 U_Y=X\setminus Z, N=N_{Y/X}, \mu_Y=\omega_Z-\omega_Y.
\]
Here are some further results from \cite{P1}. The complement $U_Y$ is the open $\Aut(X)$-orbit and $Z$ is the closed $\Aut(X)$-orbit.
The vector bundle $N$ is globally generated and we have a
$G$-equivariant vector-bundle isomorphism $N\simeq G\times^{P_Y}V_Y $
where $V_Y$ is a simple $P_Y$-module of highest weight $\mu_Y$. There is a $G$-equivariant bundle projection $p_N:U_Y\to Y$ and a $G$-equivariant isomorphism $U_Y\simeq \Tot(N)$ over $Y$, identifying $Y$ with the zero section.

 Here we give a list of weights of $V_Y$.
\[
\begin{array}{c|c|c|c}
(G,P_Y,P_Z)
&
\mu_Y=\omega_Z-\omega_Y
&
\wt(V_Y)
&
\dim V_Y
\\ \hline
(B_m,P(\omega_{m-1}),P(\omega_m))
&
\omega_m-\omega_{m-1}
&
\left\{
\mu_Y,\,
\mu_Y-\alpha_m
\right\}
&
2
\\[2mm]
(B_3,P(\omega_1),P(\omega_3))
&
\omega_3-\omega_1
&
\left\{
\begin{array}{l}
\mu_Y,\\
\mu_Y-\alpha_3,\\
\mu_Y-\alpha_2-\alpha_3,\\
\mu_Y-\alpha_2-2\alpha_3
\end{array}
\right\}
&
4
\\[5mm]
(C_m,P(\omega_{i+1}),P(\omega_i))
&
\omega_i-\omega_{i+1}
&
\left\{
\begin{array}{l}
\mu_Y,\\
\mu_Y-\alpha_i,\\
\mu_Y-\alpha_{i-1}-\alpha_i,\\
\qquad\vdots\\
\mu_Y-\alpha_1-\cdots-\alpha_i
\end{array}
\right\}
&
i+1
\\[6mm]
(F_4,P(\omega_2),P(\omega_3))
&
\omega_3-\omega_2
&
\left\{
\mu_Y,\,
\mu_Y-\alpha_3,\,
\mu_Y-\alpha_3-\alpha_4
\right\}
&
3
\\[2mm]
(G_2,P(\omega_2),P(\omega_1))
&
\omega_1-\omega_2
&
\left\{
\mu_Y,\,
\mu_Y-\alpha_1
\right\}
&
2
\end{array}
\]
Let $l_\alpha=\overline{U_{-\alpha}\cdot eP_Y}$ be the standard Schubert line, where $\alpha=\alpha_Y$. Let \(G_{\alpha}\subset G\) be the rank-one subgroup generated by \(U_{\alpha}\) and \(U_{-\alpha}\) and let $B_\alpha=G_\alpha\cap B$. Passing to its simply connected cover, we may identify $G_{\alpha}\simeq \operatorname{SL}_2$. Hence we have $l_\alpha\simeq G_\alpha/B_\alpha$. Since $V_Y$ is a simple $P_Y$-module, $R_u(P_Y)$ acts trivially on $V_Y$. In particular, every  weight $\mu\in \wt(V_Y)$ can be lifted to a $B_\alpha$ character. Hence a weight $\mu$ gives a $\operatorname{SL}_2$-linearized line bundle $G_\alpha\times^{B_\alpha}\mathbb{C}_\mu\simeq \mathcal{O}_{\mathbb{P}^1}(-\langle\mu,\alpha^\vee\rangle)$ over $l_\alpha$. We have the following proposition.
\begin{proposition}\label{N res}
$N|_{l_\alpha}\simeq \bigoplus_{\mu\in \wt(V_Y)} G_\alpha\times^{B_\alpha} \mathbb{C}_\mu$ is a direct sum of  $\operatorname{SL}_2$-linearized line bundles. Moreover, let $l\subset Y$ be a line with respect to the ample generator $L_{\omega_Y}$.  For the five Pasquier families, the
restriction of \(N\) to  $l$ is as follows:

\[
\begin{array}{c|c}
\text{Type} & N|_{l}\\
\hline
(B_m,P(\omega_{m-1}),P(\omega_m))
&
\mathcal O_{\mathbb P^{1}}(1)\oplus
\mathcal O_{\mathbb P^{1}}
\\[2mm]
(B_3,P(\omega_1),P(\omega_3))
&
\mathcal O_{\mathbb P^{1}}(1)^{\oplus2}\oplus
\mathcal O_{\mathbb P^{1}}^{\oplus2}
\\[2mm]
(C_m,P(\omega_{i+1}),P(\omega_i))
&
\mathcal O_{\mathbb P^{1}}(1)\oplus
\mathcal O_{\mathbb P^{1}}^{\oplus i}
\\[2mm]
(F_4,P(\omega_2),P(\omega_3))
&
\mathcal O_{\mathbb P^{1}}(1)\oplus
\mathcal O_{\mathbb P^{1}}^{\oplus2}
\\[2mm]
(G_2,P(\omega_2),P(\omega_1))
&
\mathcal O_{\mathbb P^{1}}(1)\oplus
\mathcal O_{\mathbb P^{1}}.
\end{array}
\]
\end{proposition}
\begin{proof}
Since $N\simeq G\times^{P_Y} V_Y$, we have $N|_{l_\alpha}\simeq \bigoplus_{\mu\in \wt(V_Y)} G_\alpha\times^{B_\alpha} \mathbb{C}_\mu\simeq \bigoplus_{\mu\in \wt(V_Y)}\mathcal{O}_{\mathbb{P}^1}(-\langle\mu,\alpha^\vee\rangle) $. A direct computation gives the splitting type of $N|_{l_\alpha}$ as the table above shows.  In four cases except $C_m$, the root $\alpha_Y$ is long and hence the variety of lines $\overline M_{0,0}(Y,1) $ is a $G$-homogeneous  variety (see \cite{LM03}, Theorem 4.3). So $N|_l$ has the same splitting type as $N|_{l_\alpha}$. For $C_m$ case, $N$ is the dual of the tautological subbundle  (see \cite{Mih07}, Proposition 4.3), so it is easy to see $N|_l=\mathcal{O}_{\mathbb{P}^1}(1)\oplus \mathcal{O}_{\mathbb{P}^1}^i$.
\end{proof}

\begin{lemma}\label{G_m-equivariant}
Let $\mathbb G_m$ act on $\mathbb P^1$ by $t\cdot z=t z$. Let $L$ be a $\mathbb{G}_m$-equivariant line bundle over $\mathbb{P}^1$. The degree of $L$ is the difference:
$$ \deg(L) = \wt (0) - \wt (\infty) .$$
Here $\wt(0)$ and $\wt({\infty})$ are weights of $\mathbb{G}_m$ action of fibers of $L$ at $0$ and $\infty$. 

Moreover, let $\lambda$ be a character of $B$ and let $ L_\lambda=G\times^B\mathbb C_{-\lambda}$.
For a dominant coweight $\alpha\in X_*(T)$, consider the
rational curve $f_\alpha:\mathbb P^1\to G/B$ obtained by
extending the orbit map
\[
t\mapsto\alpha(t)\cdot y,
\]
where $y$ is a general point in the intersection of the
two opposite big cells. Then
\[
\deg f_\alpha^* L_\lambda
=\langle\lambda-w_0\lambda,\alpha\rangle.
\]
\end{lemma}
\begin{proof}
Assume $L=\mathcal{O}_{\mathbb{P}^1}(d)$. Consider first the tautological bundle $\mathcal O_{\mathbb P^1}(-1)
\subset
\mathbb P^1\times \mathbb A^2,$
where $\mathbb G_m$ acts on $\mathbb A^2$ by $t\cdot(x,y)=(tx,y).$
This gives the natural $\mathbb G_m$-linearization  of
$\mathcal O_{\mathbb P^1}(-1)$ and it induces  a linearization $\lambda$ on
$L$ such that 
\[
\wt(0)=0, \wt(\infty)=-d.
\]
If $\lambda$ and $\lambda'$ are two $\mathbb G_m$-linearizations
of  $L$, then by definition of linearization we have
\[
\lambda^{-1}\lambda'
\in
\Gamma(\mathbb G_m\times\mathbb P^1,\mathcal O^*)
=
\mathbb C[t,t^{-1}]^*.
\]
Hence $\lambda^{-1}\lambda'=c t^a$ for some $c\in\mathbb C^*$ and $a\in\mathbb Z$. Since both linearizations restrict to the identity at
$1\in\mathbb G_m$, we have $c=1$. Thus $\lambda'=t^a\lambda.$  Hence for $\lambda'$ the
weights at two fibers are
\[
\wt(0)=a, \wt(\infty)=a-d.
\]
This proves the first part.
Now consider $f_\alpha$. Write
\[
y=u_-\cdot eB=u_+\cdot w_0B,  u_-\in U^-, u_+\in U.
\]
Since $\alpha$ is dominant, the limits
\[
c_-=\lim_{t\to\infty}\alpha(t)u_-\alpha(t)^{-1},
c_+=\lim_{t\to0}\alpha(t)u_+\alpha(t)^{-1}
\]
exist and centralize $\alpha(\mathbb G_m)$. Thus
\[
f_\alpha(\infty)=c_-\cdot eB,
f_\alpha(0)=c_+\cdot w_0B.
\]
Since $c_\pm$ commute with $\alpha(\mathbb G_m)$,
the fiber weights agree with those at $eB$ and $w_0B$.
By the definition of $ L_\lambda$, these are
$-\lambda$ and $-w_0\lambda$, respectively. Consequently,
\[
\wt(0)
=-\langle w_0\lambda,\alpha\rangle,
\wt(\infty)
=-\langle\lambda,\alpha\rangle.
\]
Applying the first assertion gives
$\deg f_\alpha^* L_\lambda =\langle\lambda-w_0\lambda,\alpha\rangle.$
\end{proof}

\begin{proposition}\label{positive pull back}
Fix $Y=G/P_Y$. A dominant coweight $\eta^\vee=\sum_i^rc_i\omega^\vee_i\in X_*(T)_{\mathbb Q}, c_i\in \mathbb N$ where $r$ is the rank of $G$ gives a rational curve  $f_\eta:\mathbb P^1\to Y$. Here is a list of curves such that the pull back of bundles $f_\eta^*N$ are ample.

\[
\begin{array}{c|c|c|c}
(G,P_Y,P_Z)
&
\eta^\vee
&
\deg f_\eta
&
f_\eta^*N
\\ \hline
(B_m,P(\omega_{m-1}),P(\omega_m))
&
\omega_1^\vee
&
2
&
\mathcal O_{\mathbb P^1}(1)^{\oplus 2}
\\[2mm]
(B_3,P(\omega_1),P(\omega_3))
&
\omega_1^\vee
&
2
&
\mathcal O_{\mathbb P^1}(1)^{\oplus 4}
\\[2mm]
(C_m,P(\omega_{i+1}),P(\omega_i))
&
\omega_m^\vee
&
i+1
&
\mathcal O_{\mathbb P^1}(1)^{\oplus(i+1)}
\\[2mm]
(F_4,P(\omega_2),P(\omega_3))
&
\omega_1^\vee
&
6
&
\mathcal O_{\mathbb P^1}(2)^{\oplus3}
\\[2mm]
(G_2,P(\omega_2),P(\omega_1))
&
\omega_2^\vee
&
4
&
\mathcal O_{\mathbb P^1}(2)^{\oplus2}
\end{array}
\]
\end{proposition}
\begin{proof}

Let $\rho:G/B\to G/P_Y=Y$ be the natural projection,
and let $\widetilde f_\eta:\mathbb P^1\to G/B$ be
the rational curve constructed in \cref{G_m-equivariant}.
Thus $f_\eta=\rho\circ\widetilde f_\eta$. For all five cases, $w_0=-1$. Hence the degree $\deg f_\eta=2\langle \omega_Y,\eta^\vee\rangle$ by \cref{G_m-equivariant}.

Recall that $N\simeq G\times_{P_Y}V_Y$. Since $B$ is a connected solvable group, there exists a filtration of $V_Y$ by $B$-submodules \[
0=V_0\subset V_1\subset\cdots\subset V_n=V_Y\]
such that $V_j/V_{j-1}\simeq\mathbb C_{\mu_j},$
where $\mu_1,\ldots,\mu_n$ are the weights of $V_Y$,
counted with multiplicities.
The filtration induces a filtration by subbundles
\[
0=E_0\subset E_1\subset\cdots
\subset E_n=f_\eta^*N,
\]
where $E_j=\widetilde f_\eta^*(G\times_B V_j)$ with quotients
$E_j/E_{j-1}
\simeq
\widetilde f_\eta^*(G\times_B\mathbb C_{\mu_j})
=
\widetilde f_\eta^* L_{-\mu_j}. $
By \cref{G_m-equivariant}, we obtain
$\deg(E_j/E_{j-1})=-2\langle\mu_j,\eta^\vee\rangle.$

Now, for each choice of $\eta^\vee$ in the table,
the list of weights of $V_Y$ shows that for all $j$ we have
\[
\langle\mu_j,\eta^\vee\rangle
=
\langle\mu_Y,\eta^\vee\rangle.
\]

Put $a=-2\langle\mu_Y,\eta^\vee\rangle.$ Then every quotient $E_j/E_{j-1}$ of the filtration is isomorphic to $\mathcal O_{\mathbb P^1}(a)$. Since
\[
\operatorname{Ext}^1_{\mathbb P^1}
(\mathcal O_{\mathbb P^1}(a),
      \mathcal O_{\mathbb P^1}(a))
=
H^1(\mathbb P^1,\mathcal O_{\mathbb P^1})=0,
\]
the filtration splits inductively. Consequently,
\[
f_\eta^*N
\simeq
\mathcal O_{\mathbb P^1}(a)^{\oplus n},
n=\dim V_Y.
\]
A direct computation gives the table above.

\end{proof}
For $X$ of each case, let $D_X$ denote the  $\deg f_\eta$ given by above table. We have the following proposition.
\begin{proposition}\label{H^1 vanish for non-homogeneous}
Fix a positive integer $k$ and $k$ general points $t_1,...,t_k$ in $Y$. Then for  every $d\ge D_Xk$, a general element $[g:\mathbb P^1\to Y,t_1,...,t_k]\in \overline M_{0,d}(Y,k)$  satisfies
\[
H^1(\mathbb P^1,g^*N(-t_1-\cdots-t_k))=0.
\]
\end{proposition}

\begin{proof}
Since $\overline M_{0,k}(Y,d)$ is irreducible (see \cite{KP00}, Corollary 1) and $H^1$ vanishing is a open condition, it suffices to prove that the locus of such stable maps is non-empty. By \cref{positive pull back} we can write $
f_{\eta}^*N \simeq \oplus_{j=1}^r\mathcal O_{\mathbb P^1}(a_j), a_j\geq 1.$
Choose a finite morphism $ u:\mathbb P^1\rightarrow\mathbb P^1$
of degree $k$, and put $g_0:=f_\eta\circ u.$ Then $\deg g_0=D_Xk$
 and we  obtain $
g_0^*N(-t_1-\cdots-t_k)
\cong
\oplus_{j=1}^r
\mathcal O_{\mathbb P^1}(ka_j-k).$ Therefore
\[
H^1(\mathbb P^1,g_0^*N(-t_1-\cdots-t_k))=0.
\]
Now let $s=d-D_Xk>0$. Choose distinct general points $
p_1,\ldots,p_s\in\mathbb P^1
\setminus\{t_1,\ldots,t_k\}.$
For each $i$, choose a general line $l_i \subset Y$ passing through $g_0(p_i)$.  We obtain a genus-zero nodal curve
\[
C_0
=
C\cup_{p_1}l_1\cup\cdots\cup_{p_s}l_s
\]
and a stable map $f_0:C_0\rightarrow Y$ of degree $d$. Define
$\mathcal F:=f_0^*N(-t_1-\cdots-t_k).$

Let
\[
\nu:\widetilde C_0=
\mathbb P^1\sqcup\bigsqcup_{i=1}^s l_i
\rightarrow C_0
\]
be the normalization. The normalization exact sequence of $C_0$  
\[
0\rightarrow\mathcal F
\rightarrow\nu_*\nu^*\mathcal F
\rightarrow
\bigoplus_{i=1}^sN_{g_0(p_i)}
\rightarrow0
\]
gives
\[
0
\rightarrow
\mathcal F
\rightarrow
g_0^*N(-t_1-\cdots-t_k)
\oplus
\bigoplus_{i=1}^s
N|_{l_i}
\rightarrow
\bigoplus_{i=1}^s
N_{g_0(p_i)}
\rightarrow
0.
\]
Taking cohomology in this exact sequence and using \cref{N res} therefore gives
\[
H^1(C_0,\mathcal F)=0.
\]

Since all irreducible components of $C_0$ are free,  every  node  of $f_0$ can be smoothed (see \cite{Kol96}, Theorem II,7.6).   By upper semicontinuity,  there is a morphism $g:\mathbb P^1\to Y$ of degree $d$ such that
\[
H^1(\mathbb P^1,g^*N(-t_1-\cdots-t_k))=0.
\]
\end{proof}
\begin{proposition} \label{lem:two-point-interpolation-N}
For general $y_1,y_2\in Y$, the evaluation morphism
\[
H^0(Y,N)\longrightarrow N_{y_1}\oplus N_{y_2}
\]
is surjective.
Consequently, if
$g:(\mathbb P^1,t_1,t_2)\to Y$ satisfies
$g(t_i)=y_i$, then
\[
H^1(\mathbb P^1,
 g^*N(-t_1-t_2))=0.
\]
\end{proposition}

\begin{proof}
Put $y_+=eP_Y$ and $y_-=w_0P_Y$. Write $W=H^0(Y,N)$.  Global generation gives $T$-equivariant injections
\[
N_{y_+}^\vee\hookrightarrow W^\vee,
N_{y_-}^\vee\hookrightarrow W^\vee.
\]
In all five cases, $w_0=-1$, so the weights of
$N_{y_-}$ are the opposites of those of $N_{y_+}$. Let $\eta^\vee$ be the weight in the table of \cref{positive pull back}.
The weights in the image of the first injection have
strictly positive pairing with $\eta^\vee$, whereas the
weights in the image of the second have strictly negative
pairing.  Their images therefore intersect trivially.
Hence
\[
N_{y_+}^\vee\oplus N_{y_-}^\vee\hookrightarrow W^\vee
\]
is injective.  Dualizing, the evaluation map
$W\to N_{y_+}\oplus N_{y_-}$ is surjective.
Since $(y_+,y_-)$ lies in the open $G$-orbit for the diagonal $G$-action
of $Y\times Y$, the same holds for general $(y_1,y_2)$.

Now $g^*N$ is globally generated, so
$H^1(\mathbb P^1,g^*N)=0$.
The restriction map
\[
H^0(\mathbb P^1,g^*N)
\rightarrow N_{y_1}\oplus N_{y_2}
\]
is surjective because its composition with
$H^0(Y,N)\to H^0(\mathbb P^1,g^*N)$
is surjective.  The restriction exact sequence 
\[
0\rightarrow g^*N(-t_1-t_2)\rightarrow g^*N\rightarrow N_{y_1}\oplus N_{y_2}\rightarrow 0
\]
then gives
$H^1(\mathbb P^1,g^*N(-t_1-t_2))=0$.
\end{proof}

\subsection{Canonical component}

\begin{definition}\label{pre:canonical-components}
For a homogeneous $X$, set
$M_{d,k}=\overline M_{0,k}(X,d)$. It is irreducible by \cite{KP00}, Corollary 1. For a non-homogeneous $X$, let $M_{d,k}(U_Y)^\circ$ denote the locus of
stable maps with smooth source and image contained in $U_Y$, and set
\[
 M_{d,m}=\overline{M_{d,m}(U_Y)^\circ}
       \subset\overline M_{0,m}(X,d).
\]
It is an irreducible component of the expected dimension 
(see \cite{GPPS21}, Proposition 2.2).
We refer to these as the \emph{canonical components} (see \cite{dJ}, Section 3). 
\end{definition}
Let $X$ be non-homogeneous, recall that $X$ contains an open set $U_Y$ with a projection $p:U_Y=\Tot(N)\to Y$. Hence a point $x\in U_Y$ can be written as $x=(y,v)$ where $y\in Y$ and $v\in N_y$.  Fix $d,m\ge 1$. Let $\mathbf x=(x_1,\ldots,x_m)\in U_Y^m$ be general where $x_i=(y_i,v_i)$, Set
\[
F_{\mathbf x}^X
=(\operatorname{ev}_{d,m}^X)^{-1}(\mathbf x),
F_{\mathbf y}^Y
=(\operatorname{ev}_{d,m}^Y)^{-1}(\mathbf y).
\]
where $\ev_{d,m}^X$ is the evaluation morphism $M_{d,m}^X\to X^m$ and $\ev_{d,m}^Y$ is the evaluation morphism $M_{d,m}^Y\to Y^m$. We have the following lemma.
\begin{lemma}\label{lem:vector-bundle-evaluation}
Assume that $\ev_{d,m}^Y:M_{d,m}^Y\rightarrow Y^m$ is dominant with an irreducible general fiber and that a general pointed map $[g:(\mathbb P^1,t_1,\ldots,t_m)\to Y]\in M_{d,m}^Y$
satisfies
\[
H^1(
\mathbb P^1,g^*N(-t_1-...-t_m)
)=0.
\]
Then $\ev_{d,m}^X:M_{d,m}^X\rightarrow X^m$
is dominant with an irreducible general fiber.
Moreover, $F_{\mathbf x}^X$ is birational to $F_{\mathbf y}^Y\times\mathbb A^q$ where $q=\deg g^*N+(1-m)\rk N$. In particular, $F_{\mathbf x}^X$ is rationally connected if $F_{\mathbf y}^Y$ is rationally connected.
\end{lemma}

\begin{proof}
Let $q: M_{d,m+1}^Y\rightarrow M_{d,m}^Y$ be the morphism forgetting the last marking. Choose a dense open subset $V\subset\overline M_{0,m}(Y,d)$ parametrizing maps with smooth domain and trivial automorphism group, and on which the required cohomology vanishing holds. Set
\[
C_V:=q^{-1}(V),
q_V:=q|_{C_V},
e:=\ev_{m+1}|_{C_V}.
\]
Let $\sigma_1,\ldots,\sigma_m$ be its marking sections. Denote $\ev_{d,k}=(\ev_1,...,\ev_k)$. Thus $e\circ\sigma_i=\operatorname{ev}_i^Y|_V.$ for each $i$. Define $\mathcal E:=(q_V)_*e^*N.$ By cohomology and base change, $\mathcal E$ is a vector bundle whose fibre at
$b=[g:C\to Y;p_1,\ldots,p_m]$ is $H^0(C,g^*N)$.

Restriction to the marking sections induces
\[
\epsilon:\mathcal E\rightarrow
\mathcal W:=\bigoplus_{i=1}^m(\operatorname{ev}_i^Y|_V)^*N.
\]
The assumed vanishing of
$H^1(C,g^*N(-p_1-\cdots-p_m))$
implies that $\epsilon$ is surjective.
Thus
\[
0\rightarrow\mathcal K
\rightarrow\mathcal E
\xrightarrow{\epsilon}\mathcal W
\rightarrow0
\]
is an exact sequence of vector bundles, where
\[
\mathcal K={q_V}_*(e^*N(-\sigma_1-...-\sigma_m)),
\operatorname{rk}\mathcal K
=\deg g^*N-m\rk N=q.
\]
A lift of $g_b:C_b\to Y$ to
$U_Y=\operatorname{Tot}(N)$ is equivalent to a section $s\in H^0(C_b,g_b^*N).$ The corresponding map is $
z\longmapsto (g_b(z),s(z)). $
It follows that $\Tot(\mathcal E)$
identifies with the open locus of maps to $U_Y$
whose projections belong to $V$.
It is a nonempty dense open subset of the canonical
component $M_{d,m}^X$. Under this identification, evaluation map $\Tot(\mathcal E)\to U_Y^k$ factors as
\[
\Tot(\mathcal E)
\xrightarrow{\Phi}
\operatorname{Tot}(\mathcal W)
=
V\times_{Y^m}U_Y^m
\rightarrow U_Y^m,
\]
where $\Phi$ is induced by $\epsilon$.

Since $\epsilon$ is surjective, $\Phi$ is an affine
bundle of relative dimension $q$,
The second morphism is the base change of
$\operatorname{ev}_{d,m}^Y|_V$. By assumption $\ev_{d,m}^Y$ has geometrically irreducible generic fiber. 
Hence the composition $\Tot(\mathcal E)\to\Tot(\mathcal W)\to U_Y^m$ is dominant and has
geometrically irreducible generic fibre.

Because $\Tot(\mathcal E)$ is dense in the integral variety
$M_{d,m}^X$, its geometric generic fibre is dense
in the geometric generic fibre of
$\ev_{d,m}^X$.
The latter is therefore irreducible as well.
It follows that the general fibres of
$\ev_{d,m}^X$ are geometrically
irreducible.

Now fix a general $\mathbf x=((y_1,v_1),\ldots,(y_m,v_m))\in U_Y^m.$
Set $B^\circ=V\cap F_{\mathbf y}^Y.$ Over $B^\circ$, the bundle $\mathcal W$ is identified
with $\bigoplus_{i=1}^m N_{y_i}\otimes\mathcal O_{B^\circ}.$
The locus of lifts with marked images $\mathbf x$ is
$T^\circ
=
\epsilon^{-1}(v_1,\ldots,v_m)
\subset\operatorname{Tot}(\mathcal E|_{B^\circ}).$
It is a torsor under $\mathcal K|_{B^\circ}$,
and hence a Zariski locally trivial affine-space
bundle of relative dimension $q$. For general $\mathbf x$, both $B^\circ$ and $T^\circ$
are nonempty and dense in the corresponding
evaluation fibres. Trivializing this affine bundle
over a smaller dense open subset shows  that
$F_{\mathbf x}^X$ is birational to $F_{\mathbf y}^Y\times\mathbb A^q$.
\end{proof}

\begin{corollary}\label{chains of two curves}
Let $X$ be  non-homogeneous. For every decomposition $d=d_1+d_2$ with
$d_1,d_2>0$, every stable map whose
domain consists of two irreducible components
$C_1\cup C_2$, with
\[
[f_i:C_i\to U_Y]\in M_{d_i,1}(U_Y)^\circ,
\]
 belongs to  $M_{d,0}$.
\end{corollary}
\begin{proof}
Let $d=d_1+d_2$, with $d_1,d_2>0$,
and let $A_i=M_{d_i,1}(U_Y)^\circ, i=1,2.$
Consider the fiber product $ B_{d_1,d_2}=A_1\times_{U_Y}A_2,$
formed using the evaluation morphisms
at the marked points.
Since every map in $A_i$ has smooth
domain and its image lies in $U_Y$,
its pullback of $T_X$ is globally
generated. Consequently, $H^1(\mathbb P^1,f_i^*T_X(-q_i))=0.$
Thus the evaluation maps $A_i\longrightarrow U_Y$ are smooth.
By \cref{lem:vector-bundle-evaluation}, their general fibers
are  irreducible.
Since $A_1$ and $A_2$ are irreducible,
the fiber product $B_{d_1,d_2}$ is
irreducible.
There is a natural gluing morphism
\[
\Delta_{d_1,d_2}:
B_{d_1,d_2}
\rightarrow
\overline M_{0,0}(X,d).
\]
Its image is therefore irreducible.

Let $[h:C_1\cup_q C_2\to U_Y]$ be a
point in the image of $\Delta_{d_1,d_2}$, with restrictions
$h_i=h|_{C_i}$. Since both $h_i^*T_X$ are globally
generated, the normalization sequence
\[
0\to h^*T_X
\to h_1^*T_X\oplus h_2^*T_X
\to T_{X,h(q)}\to0
\]
gives $H^1(C_1\cup C_2,h^*T_X)=0.$
Therefore  the node can
be smoothed. Moreover, the smoothing
can be chosen with image contained
in $U_Y$, since this is an open
condition.

It follows that $[h]$ belongs to the
closure of the smooth-domain locus
of maps to $U_Y$, hence by definition $h\in M_{d,0}$.
\end{proof}

\begin{remark}\label{remark}
In general the image of the  gluing morphism
\[
M_{e_1,m_1}\times_X M_{e_2,m_2}\to \overline{M}_{m_1+m_2-2}(X,e_1+e_2)
\]
does not lie on $M_{e_1+e_2,m_1+m_2-2}$ when $X$ is non-homogeneous. For example, take $X$ determined by $(B_6,P_5,P_6)$, then $M_{1,1}=\overline{M}_{0,1}(X,1)$ by \cite{GPPS21}. Now consider the space of chains of two lines on $Z=\operatorname{OG}(6,13)$. We have a generically finite morphism 
\[
gl_Z:M_{0,1}(Z,1)\times_Z M_{0,1}(Z,1)\to \overline M_{0,0}(X,2)
\]
Hence image of $gl_Z$ has dimension 41 by direct computation, however $\dim M_{2,0}=40$ since it has expected dimension. In general we only have the morphism
\[
\overline{M_{e_1,m_1}(U_Y)^\circ\times_X M_{e_2,m_2}(U_Y)^\circ}\to M_{e_1+e_2,m_1+m_2-2}
\]
by \cref{chains of two curves}.
\end{remark}

\subsection{Producing twisting scrolls isomorphic to $\mathbb{P}^1\times \mathbb{P}^1$}

Let $\pi:R\to\mathbb P^1$ be a rational ruled surface. For an
integer $h\geq0$, choose an isomorphism over the ruling base
$\mathbb P^1$
\[
 R\simeq\mathbb F_h
   =\mathbb P_{\mathbb P^1}\bigl(\mathcal O\oplus\mathcal O(-h)\bigr).
\]
Let $F$ be the class of a fibre and $E$ the class of a section of
minimal self-intersection. Then $E^2=-h$, $E\cdot F=1$, and $F^2=0$.
Put $F'=E+hF$.  When $h=0$, the two classes $F$ and $F'$
are the two rulings of $\mathbb P^1\times\mathbb P^1$.

\begin{definition}\label{def of twisting}
For an integer $n\ge 1$ an \textit{$n$-twisting surface} on $X$ is a ruled surface
\[
\pi : R \to \mathbb{P}^1
\]
together with a morphism
\[
f : R \to X
\]
such that
\begin{itemize}
    \item[(i)] $f^*T_X$ is globally generated.
    \item[(ii)] $(\pi, f): R\to X\times \mathbb{P}^1$ is finite and $h^1(R, N_{(\pi,f)}(-F' - nF)) = 0.$ Here \[N_{(\pi, f)} := \operatorname{Coker}(d(\pi, f) : T_{R} \to (\pi, f)^* T_{\mathbb{P}^1 \times X}).\]
\end{itemize}
The surface has \emph{class} $(d_1,d_2)$ if
$f_*F=d_1\beta_0$ and $f_*F'=d_2\beta_0$.
An \emph{$n$-twisting scroll} is an $n$-twisting surface whose fibres
have degree one.
A \emph{very twisting scroll} is a $2$-twisting surface of class
$(1,d_2)$ with $d_2>0$.
\end{definition}
\begin{proposition}
Every free irreducible rational curve  $[g:\mathbb P^1\to X]$ of degree $d>0$ belongs to the canonical component $M_{d,0}$. In particular, let $f:R\to X$ be a $n$-twisting surface of class $(d_1,d_2)$, then $f|_F$ and $f|_{F'}$ belong to $M_{d_1,0}$ and $M_{d_2,0}$.
\end{proposition}
\begin{proof}
If $X$ is homogeneous then $\overline{M}_{0,m}(X,d)$ is irreducible and there is  nothing to prove. If $X$ is non-homogeneous. If $X$ is non-homogeneous, recall that $Z=X\setminus U_Y$ and we have $\operatorname{codim}_X Z\geq2$ (see \cite{GPPS21}, Fact 1.7).  Since $g^*T_X$ is globally generated, we have
$H^1(\mathbb P^1,g^*T_X(-q))=0$ for every $q\in\mathbb P^1$. Consequently, there exists a smooth irreducible
neighbourhood $S\subset\Hom_d(\mathbb P^1,X)$
of $[g]$ such that the universal evaluation morphism
\[
\ev:S\times\mathbb P^1\rightarrow X
\]
is smooth. Define
$I:=\ev^{-1}(Z)
\subset S\times\mathbb P^1.$
Since $\ev$ is smooth and
$\operatorname{codim}_X Z\geq2$, we obtain
\[
\dim I\leq\dim S-1.
\]
The projection $I\to S$ is proper, hence its image
is a proper closed subset of $S$.
Therefore, for general $s\in S$, the corresponding
morphism $g_s$ satisfies $g_s(\mathbb P^1)\subset U_Y.$ Hence $[g]$ is a limit of elements belong to ${M}_{d,0}(U_Y)^{\circ}$ and we have $[g]\in M_{d,0}.$ In particular, $f|_F$ and $f|_{F'}$ are free irreducible rational curves since $f^*T_X$ is globally generated. So their stable maps belong to canonical components.
\end{proof}
\begin{lemma}\label{lem:scroll-closed-immersion}
Let $f:R\to X$ be a twisting scroll. Then
$(\pi,f):R\rightarrow\mathbb P^1\times X$
is a closed immersion. In particular, $ N_{(\pi,f)}$ is locally free and we have an exact sequence
\[
 0\rightarrow T_{R/\mathbb P^1}
  \rightarrow f^*T_X
  \rightarrow N_{(\pi,f)}\rightarrow0.
\]
\end{lemma}

\begin{proof}
For every geometric point $t$ of $\mathbb P^1$, $f|_{F_t}$ is a closed immersion where  $F_t\simeq\mathbb P^1$ is a ruling fiber. If two geometric points $p,q\in R$ have the same
image under $(\pi,f)$, then they belong to the same
ruling fibre and have the same image under $f$.
Thus $p=q$, so $(\pi,f)$ is universally injective. Moreover, if $v\in T_pR$ satisfies $d(\pi,f)_p(v)=0$,
then $d\pi_p(v)=0$, and hence $v\in T_pF_{\pi(p)}$.
Since $f|_{F_{\pi(p)}}$ is a closed immersion,
the equality $df_p(v)=0$ implies $v=0$.
Therefore $(\pi,f)$ is unramified. Hence $(\pi,f)$ is proper, unramified, and universally injective and thus it is a closed immersion (see \cite{Stacks}, Tag04XV). In particular, by definition $N_{(\pi,f)}$ is locally free.

Since $(\pi,f)$ is a closed immersion, combining the normal sequence
\[
0\rightarrow T_R
\xrightarrow{(d\pi,df)}
\pi^*T_{\mathbb P^1}\oplus f^*T_X
\rightarrow N_{(\pi,f)}
\rightarrow 0.
\]
with the relative tangent sequence
\[
0\rightarrow T_{R/\mathbb P^1}
\rightarrow T_R
\xrightarrow{d\pi}
\pi^*T_{\mathbb P^1}
\rightarrow0.
\]
gives 
\[
 0\rightarrow T_{R/\mathbb P^1}
  \rightarrow f^*T_X
  \rightarrow N_{(\pi,f)}\rightarrow0.
\]
\end{proof}

\begin{lemma}\label{pre:scroll-unobstructed}
Let $(\pi,f):R\to\mathbb P^1\times X$ be a $n$-twisting scroll. Then
\[
 H^1(R,f^*T_X)=0.
\]
\end{lemma}

\begin{proof}
Write $R=\mathbb F_h$ and
$\mathcal N= N_{(\pi,f)}$.
The restriction $\mathcal N|_F$ is globally generated, since it is a
quotient of $f^*T_X|_F$. In particular, $H^1(F,\mathcal N|_F(-1))=0$.
Taking long cohomology group in the exact sequence 
\[
0\to \mathcal N(-F'-nF)\to \mathcal N(-F'-(n-1)F)\to \mathcal N|_F(-1)\to 0
\]
gives $H^1(R,\mathcal N(-F'-(n-1)F))=0$. Since $-E=-F'-nF+(h+n)F$, repeating this process  gives
\[
 H^1(R,\mathcal N(-E))=0,
\]
The relative tangent bundle is
$T_{R/\mathbb P^1}=\mathcal O_R(2E+hF)$, so
$T_{R/\mathbb P^1}(-E)=\mathcal O_R(F')$. Since $\pi_*\mathcal O_R(F')\simeq \mathcal O_{\mathbb{P}^1}\oplus \mathcal{O}_{\mathbb{P}^1} (h)$, by Leray spectral sequence we have $H^1(R,\mathcal O_R(F'))=0$.
Twisting 
\[
 0\rightarrow T_{R/\mathbb P^1}
  \rightarrow f^*T_X
  \rightarrow \mathcal N\rightarrow0.
\] by $\mathcal{O}(-E)$ therefore yields
$H^1(R,f^*T_X(-E))=0$.
Since $f^*T_X|_E$ is globally generated on $E\simeq\mathbb P^1$, the
sequence
\[
 0\rightarrow f^*T_X(-E)\rightarrow f^*T_X
   \rightarrow f^*T_X|_E\rightarrow0
\]
now gives the claimed vanishing.
\end{proof}
\begin{remark}\label{keep F fixed}
Using the same argument with
\[
 0\rightarrow f^*T_X(-E-F)\rightarrow f^*T_X(-F)
   \rightarrow f^*T_X|_E\otimes \mathcal O_E(-1)\rightarrow0
\]
we can also get $H^1(R,f^*T_X(-F))=0$.
\end{remark}

Here we give a method to construct a very twisting scroll.
Let $Q$ be a quasi projective and irreducible subscheme of the canonical component $M_{1,0}$. Let $\mathcal C:=M_{1,1}\times_{M_{1,0}} Q$ be the universal curve over $Q$. Assume there is a morphism $\sigma:  \mathbb{P}^1 \rightarrow \mathcal C$. We have the following diagram:

\[
 \begin{tikzcd}[column sep=large]
\mathbb{P}^1\arrow[r,"\sigma"]\arrow[dr,"\tau"]& \mathcal C \arrow[r,"p"] \arrow[d,"q"'] & X \\
 &Q
 \end{tikzcd}
\]
Here $p=\ev_{1,1}|_{\mathcal C}$, $q$ is the forgetting one point morphism and $\tau:=q\circ\sigma$. This gives 
\[
 R=\mathbb P^1\times_{\tau,Q,q}\mathcal C.
\]
  Then $q$ is a smooth proper morphism whose
geometric fibres are isomorphic to $\mathbb P^1$.
Hence its base change $\pi:R=\mathbb P^1\times_Q\mathcal C
\rightarrow\mathbb P^1$
is also smooth and proper with fibers
isomorphic to $\mathbb P^1$ and $R$ is a smooth ruled surface. Write  $\eta:R\to\mathcal C$ for the projections, $f=p\circ\eta$, and $E_\sigma\subset R$ for the section
induced by $\sigma$.

\begin{proposition}\label{create twisting surface}
Assume that the lines parametrized by $Q$ are free, that $p$ is smooth,
and that $Q\to M_{1,0}$ is unramified.
Suppose also that $p\circ\sigma$ is free and that
$\sigma^*T_p$ and $\sigma^*T_q$ are ample.
If $X$ is non-homogeneous, assume that $p(\mathcal C)\subset U_Y$.
Then $(\pi,f):R\to X\times \mathbb P^1$ is a very twisting scroll.
\end{proposition}
\begin{proof}
This is a special case of \cite{D1}, Proposition 15.1.
\end{proof}

\begin{lemma}\label{pre:scroll-base-change}
Let $(\pi,f)$ be an $n$-twisting scroll, and let
$u:\mathbb P^1\to\mathbb P^1$ have degree $b\geq1$.
The pullback ruled surface 
\[
\begin{tikzcd}
\widetilde R=
\mathbb{P}^1
\times_{\mathbb{P}^1} R
\arrow[r,"p"]
\arrow[d,"\widetilde \pi"]
&
R
\arrow[d,"\pi"]
\\
\mathbb{P}^1
\arrow[r,"u"]
&
\mathbb{P}^1
\end{tikzcd}
\]
with its induced map to $X$, is again
$n$-twisting. If $R=\mathbb F_h$ has class $(1,d)$, the pullback is
$\mathbb F_{bh}$ and has class $(1,bd)$.
\end{lemma}

\begin{proof}
Since $u$ has degree $b$, we have
\[
\widetilde R\simeq \mathbb P_{\mathbb P^1}(u^*\mathcal O\oplus u^*\mathcal O(-h))\simeq \mathbb F_{bh}.
\]
The section of minimal self-intersection $\widetilde E$ is $p^*E$ and the fiber class $\widetilde F$ satisfies $b\widetilde F=p^* F$.  Hence we have $\widetilde F'=p^*F'$. Write $\widetilde f=f\circ p$.  Since $(\widetilde\pi,\widetilde f)$ is the
flat base change of $(\pi,f)$, we have
\[
N_{(\widetilde\pi,\widetilde f)}
\simeq p^*N_{(\pi,f)}.
\]
Moreover, $(\widetilde\pi,\widetilde f)$ is finite
and $\widetilde f^*T_X=p^*f^*T_X$ is globally
generated. Set $\mathcal N=N_{(\pi,f)}$ and $\mathcal A:=\pi_*(\mathcal N(-F')).$ Since $N$ is globally generated we have $H^1(F,N|_F(-1))=0$ for every ruling fiber $F$. By cohomology and base change  $\mathcal A$ is locally free. The very twisting condition gives
\[
0=H^1(R,N(-F'-2F))
\simeq H^1(\mathbb P^1,\mathcal A(-2)).
\]
 Hence $\mathcal A$ is ample. By flat base change we have 
$\widetilde\pi_*
\left(p^*N(-\widetilde F')\right)
\simeq u^*\mathcal A,$
and the corresponding first higher direct
image vanishes. Consequently,
\[
H^1(
\widetilde R,
N_{(\widetilde\pi,\widetilde f)}
(-\widetilde F'-2\widetilde F))
\simeq
H^1(\mathbb P^1,u^*\mathcal A(-2))
\simeq
\bigoplus_j
H^1(\mathbb P^1,\mathcal O(ba_j-2))
=0.
\]
Thus $(\widetilde\pi,\widetilde f)$ is again
a very twisting scroll.

By projection formula we have
\[
\widetilde f^*\mathcal O_X(1)\cdot\widetilde F'
=b(f^*\mathcal O_X(1)\cdot F')
=bd.
\]
Hence the base-changed scroll has class $(1,bd)$.
\end{proof}

\begin{proposition}\label{deformation of R}
Suppose $X$ has a very twisting scroll $\mathbb F_h$ of class $(1,d)$.
Then $X$ has a very twisting scroll with source
$\mathbb P^1\times\mathbb P^1$ of class
\[
 \begin{cases}
 (1,d-h/2),&h\text{ even},\\
 (1,2d-h),&h\text{ odd}.
 \end{cases}
\]
If $X$ is non-homogeneous and the original image is contained in $U_Y$, the new image can also be chosen in $U_Y$.
\end{proposition}
\begin{proof}
First we assume $h=2k$. Let $[u:v]$ be homogeneous coordinates on
$\mathbb P^1$, and let $t$ be the coordinate on
$\mathbb A^1$. Define a rank-two vector bundle
$\mathcal V$ on $\mathbb P^1\times\mathbb A^1$
by the exact sequence
\[
0\to\mathcal O(-k)
\xrightarrow{(t,u^k,v^k)}
\mathcal O(-k)\oplus\mathcal O^{\oplus2}
\to\mathcal V\to0.
\]
When $t=0$, the standard exact sequence
$0\to\mathcal O(-k)
\xrightarrow{(u^k,v^k)}
\mathcal O^{\oplus2}
\to\mathcal O(k)\to0$
gives $\mathcal V_0
\simeq\mathcal O(-k)\oplus\mathcal O(k).$
When $t\ne0$, the first component of the defining
map is invertible, so $
\mathcal V_t\simeq\mathcal O^{\oplus2}.$
Consequently, the projective bundle
$\mathcal R =\mathbb P_{\mathbb P^1\times\mathbb A^1}
(\mathcal V)$
defines a smooth family with
\[
\mathcal R_0\simeq\mathbb F_{2k}=R,
\mathcal R_t\simeq\mathbb P^1\times\mathbb P^1,t\ne0.
\]
Since by \cref{pre:scroll-unobstructed} $H^1(R,f^*T_X)=0$ and $X$ is smooth,
the natural morphism
\[
\underline{\operatorname{Hom}}_{\mathbb A^1}
(\mathcal R,X\times\mathbb A^1)\rightarrow\mathbb A^1
\]
is smooth at the point $[f]$ over $0$.
Thus, after replacing $\mathbb A^1$ by an
étale neighborhood $\Delta$ of $0$, there
exists a family of morphisms
\[
J:\mathcal R_\Delta\to X
\]
whose restriction to the central fiber is $f$ (see \cite{Stacks}, Tag08U8) . Write $f_t= J|_{\mathcal R_t}$. By openness of global generation and upper
semicontinuity of cohomology, after shrinking
$\Delta$ we may assume that every
$(\pi_t,f_t)$ is again a very twisting scroll.  Let $H$ be an ample generator of $\Pic(X)$. Put 
$\mathcal L=J^*H,
L_t=\mathcal L|_{\mathcal R_t}=f_t^*H.$ The Euler characteristic $\chi(\mathcal R_t,L_t^{\otimes n})$ is independent of $t$ for every integer $n$. By the Riemann--Roch theorem  we have 
\[
\chi(\mathcal R_t,L_t^{\otimes n})
=
\frac{n^2}{2}L_t^2
-\frac{n}{2}L_t\cdot K_{\mathcal R_t}
+\chi(\mathcal O_{\mathcal R_t}).
\]
Hence $(f_t^*H)^2$ is a deformation invariant. On the central fibre $R\simeq\mathbb F_h$, we have $f_0^*H\equiv E+dF.$
and hence $(f_0^*H)^2=(E+dF)^2=2d-h.$
On a general fibre
$\mathcal R_t\simeq\mathbb P^1\times\mathbb P^1$,
write $f_t^*H\equiv E_t+d_tF_t.$ Since $E_t^2=F_t^2=0$ and $E_t\cdot F_t=1$,
we obtain $(f_t^*H)^2=2d_t.$
Therefore $d_t=d-\frac h2.$
Now suppose that $h$ is odd. By \cref{pre:scroll-base-change} we obtain a very twisting scroll $\mathbb F_{2h}$ of class $(1,2d)$ and hence there is a very twisting scroll $\mathbb P^1\times \mathbb P^1$ of class $(1,2d-h)$.

Finally, since $U_Y$ is open and by assumption $f(R)\subset U_Y$, we can shrink $\Delta$ such that  $J(\mathcal R_\Delta)\subset U_Y$. Hence the new image can also be chosen in $U_Y$.
\end{proof}

\begin{corollary} \label{remark on degree of R}
If $X$ has a very twisting scroll $R\simeq \mathbb F_h$ induced by $\sigma:\mathbb P^1\to \mathcal C$ as in \cref{create twisting surface}, Then $X$ has a very twisting scroll with source
$\mathbb P^1\times\mathbb P^1$ of class
\[
 \begin{cases}
 (1,e/2),& \sigma^*T_q \text{ even},\\
 (1,e),&\sigma^*T_q\text{ odd}.
 \end{cases}
\]
 where 
\[
e=2\deg_{\mathcal{O}_X(1)}(E_\sigma)-\deg(\sigma^*T_q)
\]
\end{corollary}

\begin{proof}
Assume that the very twisting scroll $R\simeq \mathbb F_h$ has class $(1,d)$. 
 Let $H$ be an ample generator of $\Pic(X)$. We have \(F'\equiv E+hF\) and $f^*H\equiv E+dF$. For the section $E_\sigma$ there is an integer $a$ such that $E_\sigma\equiv F'+aF$. Hence we have $E_\sigma\cdot f^*H=d+a$ and the self-intersection $E_\sigma^2=h+2a$. Therefore
$a=\frac{E_\sigma^2-h}{2}$. Since $E_\sigma^2=\deg(\sigma^*T_q)$ (see \cite{D1}, Lemma 12.6) we obtain that $R$ is a very twisting scroll of class $(1,d)$ where 
\[
d=\deg_{\mathcal{O}_X(1)}(E_\sigma)-\frac{\deg(\sigma^*T_q)-h}{2}.  
\]
Hence $h\equiv \deg(\sigma^*T_q$) (mod 2). By \cref{deformation of R} we obtain the result.
\end{proof}
Now we construct a very twisting scroll on homogeneous $X=G/P_i$. Let $\eta^\vee=\sum_{i=1}^rc_i\omega_i^\vee \in X_*(T)_\mathbb Q, c_i\in \mathbb Z_{>0}$ be a strictly dominant coweight.  Recall that by \cref{G_m-equivariant}, $\eta^\vee$ gives a rational curve  $f_{\eta^\vee}:\mathbb P^1\rightarrow G/B$.  Let $l=\overline{U_{-\alpha_i}\cdot eP_i}$ be the standard Schubert line. Set $Q=G\cdot[\ell]\subset\overline M_{0,0}(X,1)$ which is a closed homogeneous subvariety. Then we have the incidence variety $\mathcal C= \{(x,[l'])\in X\times Q:x\in l'\}.$ Write $G_l=\operatorname{Stab}_G(l)$. We have $\mathcal C=G/G_l\cap P_i$ which is also homogeneous for the diagonal action $g\cdot(x,[l'])=(gx,[gl'])$. Hence we have a diagram
\[
 \begin{tikzcd}[column sep=large]
\mathbb{P}^1\arrow[r,"\sigma"]\arrow[dr,"\tau"]& \mathcal C \arrow[r,"p"] \arrow[d,"q"'] & X \\
 &Q
 \end{tikzcd}
\]
where $\sigma$ is the composition of $f_{\eta^\vee}$ and the projection $G/B\rightarrow \mathcal C=G/G_l\cap P_i.$ We have the following proposition.
\begin{proposition}\label{very twisting scrolls on G/P_i}
If $X=G/P_i$ is homogeneous, let $\eta^\vee=\sum_{i=1}^rc_i\omega_i^\vee \in X_*(T)_\mathbb Q, c_i\in \mathbb Z_{>0}$ be a strictly dominant coweight.  Then $X$ has a  very twisting scroll $\Sigma=\mathbb{P}^1\times\mathbb{P}^1$ of class \[
 \begin{cases}
 (1,e/2),& \deg(\sigma^*T_q) \text{ even},\\
 (1,e),&\deg(\sigma^*T_q)\text{ odd}.
 \end{cases}
\]
 where 
\[
\sigma^*T_q=\langle \alpha_i- w_0\alpha_i, \eta^\vee \rangle, e=2\langle \omega_i- w_0\omega_i, \eta^\vee \rangle-\langle \alpha_i- w_0\alpha_i, \eta^\vee \rangle.
\]
Moreover, a fiber $F$ of $\Sigma\rightarrow \mathbb P^1$ can be chosen to the standard  Schubert line $l=\overline{U_{-\alpha_i}\cdot eP_i}$.

\end{proposition}
\begin{proof}
Let $P$ be a parabolic subgroup of $G$ and let $\operatorname{pr}:G/B\rightarrow G/P$.  Then $h_{\eta^\vee}^*T_{\operatorname{pr}}$ is ample by a  weight computation (see \cite{D1}, Chapter 14). The relative tangent bundles $T_p$ and $T_q$ are quotients of the corresponding relative tangent bundles on $G/B$, so both $\sigma^*T_p$ and $\sigma^*T_q$ are ample.

All hypotheses of \cref{create twisting surface} hold for the incidence
family: its lines are free because $T_X$ is globally generated; $p$
is smooth by homogeneity; the orbit inclusion
$Q\hookrightarrow\overline M_{0,0}(X,1)$ is unramified; the curve
$p\circ\sigma$ is free; and the two relative tangent pullbacks
are ample.  Hence the associated ruled surface is a very twisting
scroll. 

 Assume $\sigma$ induces a surface $R$ of class $(1,d)$. Then by \cref{G_m-equivariant},  $d=\langle \omega_i- w_0\omega_i, \eta^\vee \rangle$. The forgetful morphism $q:\mathcal C\to Q$ is the projection $G/P_l\cap P_i\rightarrow G/P_l$ and hence $T_q=L_{\alpha_i}$. Then by \cref{G_m-equivariant}, $\deg\sigma^*T_q=\langle \alpha_i- w_0\alpha_i, \eta^\vee \rangle$.  By \cref{remark on degree of R} we get the result.

The original scroll $f:R\to X$ given by $\tau:\mathbb P^1\to Q=G\cdot[l]$  contains $l$ as a fiber. The obstruction of deformation $R$ to $\mathbb P^1\times \mathbb P^1$ while keeping $l$ fixed lies on $H^1(R,f^*T_X(-F))$, which is equal to $0$ by \cref{keep F fixed}. This completes the proof.
\end{proof}
Here the very twisting scroll $\mathbb P^1\times \mathbb P^1\rightarrow X$ induces a morphism $\lambda:\mathbb P^1\to M_{1,0}$.  When $\alpha_i$ is a long root, $M_{1,0}=Q$ is homogeneous and $\lambda$ is automatically free. When $\alpha_i$ is a  short root, the statement still holds.
\begin{proposition}\label{free rational curve lambda}
 A very twisting scroll $f:R=\mathbb P^1\times \mathbb P^1\rightarrow X$ induces a  free rational curve $\lambda:\mathbb P^1\rightarrow M_{1,0}$.
\end{proposition}
\begin{proof}
Let $u: M_{1,1}\to M_{1,0}$ be the forgetful morphism and $p:M_{1,1}\to X$ be the evaluation morphism. Since $f$ induces a map $\lambda:B\to M_{0,0}$,  there is a Cartesian diagram 
\[
\begin{tikzcd}
 R
\arrow[r,"\eta"]
\arrow[d,"\pi"]
&
M_{1,1}
\arrow[d,"u"]
\\
B
\arrow[r,"\lambda"]
&
M_{1,0}.
\end{tikzcd}
\]
Consider the closed immersion $(u,p): M_{1,1}\hookrightarrow
M_{1,0}\times X$, we have an exact sequence
\[
0\rightarrow T_{M_{1,1}}\rightarrow u^*T_{M_{1,0}}\oplus p^*T_X\rightarrow \mathscr N\rightarrow 0.
\]
Since both $p$ and $q$ are smooth, we have
\[
\mathscr N \simeq
\operatorname{Coker}
(T_u\xrightarrow{dp}p^*T_X) \simeq
\operatorname{Coker}
(T_p\xrightarrow{du}u^*T_{M_{1,0}}).
\]
In particular, for every line $L\subset X$ we  have $\mathscr N|_L\simeq N_{L/X}$.  Since $T_{[L]}M_{1,0}\simeq H^0(L,N_{L/X})$, restricting to $L$ we obtain the evaluation sequence
\[
0\rightarrow T_p|_L\rightarrow H^0(L,N_{L/X})\otimes \mathcal O_L\rightarrow N_{L/X}\rightarrow 0.
\]
Write $N_{L/X}\simeq \mathcal O_L(1)^{ r} \oplus\mathcal O_L^{ s}$. The evaluation sequence therefore gives $T_p|_L\simeq \mathcal O_L(-1)^r$.  In the Cartesian diagram the relative normal sequences of $\mathscr N$ and $N_{(\pi,f)}$ identify
$\eta^*\mathscr N\simeq N_{(\pi,f)}$. Hence  we have
\[
0\rightarrow \eta^*T_p\rightarrow  \pi^*\lambda^*T_{M_{1,0}}\rightarrow N_{(\pi,f)}\rightarrow 0.
\]
Since $H^0(L,T_p|_L)=H^1(L,T_p|_L)=0$, by cohomology and base change we have $\pi_*\eta^*T_p=R^1\pi_*\eta^*T_p=0$. So we have \[\lambda^*T_{M_{1,0}}\simeq\pi_*\pi^*\lambda^*T_{M_{1,0}}\simeq \pi_*N_{(\pi,f)}.\]
Now let $s:\mathbb P^1\to R$ be the section with image $E$, then $s^*N_{(\pi,f)}\simeq (\pi|_E)_*(N_{(\pi,f)}|_E)$. The exact sequence

\[
0\rightarrow \pi_*N_{(\pi,f)}(-E)
\rightarrow \pi_*N_{(\pi,f)}
\rightarrow (\pi|_E)_*(N_{(\pi,f)}|_E)
\rightarrow 0.
\]
therefore gives
\[
0\rightarrow \pi_*N_{(\pi,f)}(-E)
\rightarrow\lambda^*T_{ M_{1,0}}
\rightarrow s^*N_{(\pi,f)}
\rightarrow0.
\]
Applying Leray spectral sequence we obtain
\[
H^1(R,N_{(\pi,f)}(-E-2F))=H^1(\mathbb P^1,(\pi_*(N_{(\pi,f)}(-E)))(-2))=0.
\]
Hence $\pi_*N_{(\pi,f)}(-E)$ is ample. Since $s^*N_{(\pi,f)}$ is globally generated, $\lambda^*T_{M_{1,0}}$ is globally generated and hence $\lambda$ gives a free curve.
\end{proof}

\subsection{Producing very twisting surface ruling by higher degree curves}
In this section we assume $X=G/P_\alpha$ is homogeneous of Picard rank 1 and $\dim X\ge 2$.  Let $f:R=B\times\mathbb{P}^1\to X$ be a ruled surface on $X$  where $B=\mathbb P^1$ is  the base curve. Let $E$ be the minimal section and $F$ be the fiber class. Let $\pi:R\to B$ be the projection and let $q: R\to \mathbb P^1$ be the projection to the second component.  By definition of $N_{(\pi,f)}$ we have
\[
0\rightarrow T_{R/B}\to f^*T_X\to N_{(\pi,f)}\to 0.
\]
Since $T_{R/B}\simeq q^*T_{\mathbb P^1}\simeq q^*\mathcal O_{\mathbb P^1}(2)\simeq \mathcal O_R(2E)$. Twisting the exact sequence by $q^*\mathcal O(-1)$ and pushing forward via $\pi$ we obtain
\[
0\to H^0(B,\mathcal O_B(1))\otimes \mathcal O_B\to \pi_*(f^*T_X(-E))\to \pi_*(N_{(\pi,f)}(-E))\to 0.
\]
For convenience we put $D_f=\pi_*(f^*T_X(-E))$ and $A_f=\pi_*(N_{(\pi,f)}(-E)).$ Applying Leray spectral sequence we obtain
\[
H^1(R,N_{(\pi,f)}(-E-2F))=H^1(\mathbb P^1,A_f(-2)).
\]
Hence $f:R\to X$ is a very twisting surface if and only if  $A_f$ is ample.

The strategy of constructing twisting surfaces is same as \cref{pre:scroll-base-change}.  Let $v:\mathbb P^1\to \mathbb P^1 $ be a morphism of degree $a$. Consider the flat base change via $v$, we have 
\[
\begin{tikzcd}
\widetilde R=
\mathbb{P}^1
\times_{\mathbb{P}^1} R
\arrow[r,"p"]
\arrow[d,"\widetilde q"]
&
R=B\times \mathbb P^1
\arrow[d,"q"]
\\
\mathbb{P}^1
\arrow[r,"v"]
&
\mathbb{P}^1
\end{tikzcd}
\]
Let $\widetilde \pi= \pi\circ p$ and $\widetilde f=f\circ p$. 

\begin{proposition}\label{very twisting surface}
If $(\pi,f): R\rightarrow \mathbb P^1\times X$ is a very twisting scroll of class $(1,d)$ and $D_f$ is ample, then $(\widetilde \pi,\widetilde f): \widetilde R\rightarrow \mathbb P^1\times X$ is a very twisting surface of class $(a,d)$.
\end{proposition}
\begin{proof}
Since $v$ is finite and flat of degree
$a$, the sheaf $v_*\mathcal O_{\mathbb P^1}(-1)$ is a vector bundle of rank $a$. Write $v_*\mathcal O_{\mathbb P^1}(-1) \simeq
\bigoplus_{i=1}^a\mathcal O_{\mathbb P^1}(b_i)$.
Since
$H^0(\mathbb P^1,v_*\mathcal O(-1))
=
H^0(\mathbb P^1,\mathcal O_{\mathbb P^1}(-1))
=0,$
we have $b_i\leq-1$ for every $i$.  Since Riemann-Roch theorem on $\mathbb P^1$ gives $\sum_{i=1}^a(b_i+1)=0$, we conclude that
$b_i=-1$ for all $i$. Hence
\[
v_*\mathcal O_{\mathbb P^1}(-1)
\simeq\mathcal O_{\mathbb P^1}(-1)^{\oplus a}.
\]

Since $\widetilde f=f\circ p$ and $\widetilde \pi=\pi\circ p$, the projection formula gives 
\[
D_{\widetilde f}=\widetilde \pi_*(\widetilde f^*T_X\otimes \widetilde q^*\mathcal O_{\mathbb P^1}(-1))=\pi_*p_*(
p^*f^*T_X\otimes \widetilde q^*\mathcal O_{\mathbb P^1}(-1)
)\simeq\pi_*(
f^*T_X\otimes p_*\widetilde q^*\mathcal O_{\mathbb P^1}(-1)).
\]
Since  $q$ is flat, flat base change gives
\[
p_*\widetilde q^*\mathcal O_{\mathbb P^1}(-1)
\simeq q^*v_*\mathcal O_{\mathbb P^1}(-1).
\]
Consequently,
\[
D_{\widetilde f} \simeq\pi_*(
f^*T_X\otimes q^*\mathcal O_{\mathbb P^1}(-1)^{\oplus a}
) \simeq D_f^{\oplus a}.
\]
Since $D_f$ is ample we have  $D_{\widetilde f}$ is ample. Hence  $A_{\widetilde f}$ is ample. This completes the proof.
\end{proof}

By \cref{very twisting scrolls on G/P_i}  there is a very twisting scroll $f:R=B\times \mathbb P^1\rightarrow X$ of class $(1,d)$ for some $d$. Moreover we can choose a closed point $b_0\in B$ such that $j:b_0\times \mathbb P^1\rightarrow X$ is the standard Schubert line. Now we put 
\[
V=H^0(l,j^*T_X(-1)), V'=H^0(l,T_l(-1)).
\]
Hence $V=(D_f)_{b_0}$ and we have an exact sequence 
\[
0\rightarrow V'\otimes \mathcal O_B\rightarrow D_f\rightarrow A_f\rightarrow 0.
\]
Since $f$ gives a very twisting scroll we have $A_f$ is ample. Hence $D_f$ is nef. Then we write $D_f=D_f^{>0}\oplus \mathcal O_B^t$ and let $W=(D_f^{>0})_{b_0}$.  The morphism $V'\otimes \mathcal O_l\rightarrow D_f\rightarrow D_f/(D_f)^{>0}$ gives a surjective map $V'\to V/W$.  Indeed,  If the map $V'\otimes \mathcal O_l\to D_f/D_f^{>0} $  were not surjective, its nonzero trivial cokernel would be a quotient of the ample bundle $A_f$, which is impossible. Hence we obtain $V'+W=V$ and $\dim V/W\le 2$.
Write $G_l=\operatorname{Stab}_G(l)$. Then $V'$ and $V$ are $G_l$ representations.
\begin{lemma}\label{three components}
There is no $G_l$-invariant complement of $V'$ in $V$. In particular, there are $g_1,g_2,g_3\in G_l$ such that $V=g_1W+g_2W+g_3W.$
\end{lemma}
\begin{proof}
Since $\dim X\ge 2$ and $X=G/P_\alpha$, we can  choose a simple
root $\beta$ adjacent to $\alpha$. Hence $\langle\alpha,\beta^\vee\rangle\neq 0$. Choose root vectors
$e_\beta\in \mathfrak g_\beta, e_{-\beta}\in \mathfrak g_{-\beta}, h_\beta=[e_\beta,e_{-\beta}]\in \mathfrak t$ and write  $o=eP_\alpha\in l$. There is a global section  $s\in H^0(l,\mathcal O_l(1))$
whose zero divisor is $o$. Since $e_\beta\in\mathfrak p_\alpha$, its induced vector field vanishes at $o$, and hence
\[
z:=f_\beta|_\ell/s\in V=H^0(l,T_X|_l(-1))
\]
is regular.
The root subgroup $U_\beta$ fixes $l$ pointwise:
it fixes $o$ and commutes with $U_{-\alpha}$. Hence $U_\beta\in G_l$.
It also acts trivially on $\mathcal O_l(1)$, because a
unipotent group has no nontrivial character.
Thus $e_\beta\cdot V'=0$. Since $l$  is a $T$-fixed line, we have $h_\beta|_l\in H^0(l,T_l)$. Hence
\[
e_\beta \cdot z
=
\pm h_\beta|_l/s
\in V'\setminus\{0\}.
\]
Nonvanishing follows from
$\langle\alpha,\beta^\vee\rangle\neq0$, since
$h_\beta$ acts on the root coordinate of $\ell$
with that nonzero weight.
If $V=V'\oplus V''$ were an invariant decomposition,
writing $z=v'+v''$ would force the same nonzero vector
$e_\beta \cdot z=e_\beta\cdot v''$
to lie in both $V'$ and $V''$, a contradiction.

Now put $W'=\sum_{g\in G_l}gW.$ It is invariant and satisfies $W'+V'=V$.
Irreducibility of $V'$ implies that $W'\cap V'$ is
either zero or $V'$. Since there is no $G_l$-invariant complement of $V'$  in $V$. We have $W'=V$. Since $\dim V/W\le 2$, we can choose  $g_1,g_2,g_3\in G_l$ such that $g_1W+g_2W+g_3W=V$.
\end{proof}

\begin{proposition}\label{very twisting surfaces of a}
Let $f:B\times \mathbb P^1\rightarrow X$ be a very twisting scroll given by \cref{very twisting scrolls on G/P_i}  of class $(1,d)$ for some positive integer $d$ . Then there is a very twisting scroll $h:\mathbb P^1\times\mathbb P^1\rightarrow X$ of class $(1,3d)$  such that $D_h$ is ample. Hence there is a very twisting surface $\mathbb P^1\times \mathbb P^1$ of class $(a,3d)$ for any $a\in \mathbb Z_{>0}$.
\end{proposition}
\begin{proof}
Let $u: M_{1,1}\to M_{1,0}$ be the forgetful morphism and $p:M_{1,1}\to X$ be the evaluation morphism.  Define
\[
\mathcal E:=u_*p^*\mathcal O_X(1), \mathcal D:=
u_*(p^*T_X\otimes p^*\mathcal O_X(-1)).\]
Cohomology and base change show that $\mathcal E$
and $\mathcal D$ are vector bundles.    By  \cref{very twisting scrolls on G/P_i} there is a very twisting scroll $R=B\times \mathbb P^1$ of class $(1,d)$ for some positive integer $d$ such that we can choose  $b_0\in B$ and the induced map $j:b_0\times \mathbb P^1\to X$ is the standard Schubert line on $X$. Recall that $q$ is the projection $B\times \mathbb P^1\rightarrow \mathbb P^1$. Since $f:R\to X$ has class $(1,d)$ , we have $f^*\mathcal O_X(1)\simeq q^*\mathcal O_{\mathbb P^1}(1)\otimes \pi^*\mathcal O_B(d)$.  Since $f$ induces a map $\lambda:B\rightarrow M_{1,0}$, in the Cartesian diagram 
\[
\begin{tikzcd}
 R
\arrow[r,"\eta"]
\arrow[d,"\pi"]
&
M_{1,1}
\arrow[d,"u"]
\\
B
\arrow[r,"\lambda"]
&
M_{1,0}.
\end{tikzcd}
\]
we know that base change and the projection formula therefore give
\[
\lambda^*\mathcal E\simeq \mathcal O_B(d)^2, D_f\simeq\lambda^*\mathcal D\otimes \mathcal O_B(d).
\]

By \cref{three components} we can choose $g_1,g_2,g_3\in G_l$ such that $(D_f)_{b_0}=\sum_{i=1}^3g_i(D_f^{>0})_{b_0}$. For $i=1,2,3$, let $C_i\simeq B$ and put $\lambda_i=g_i\lambda$. Each $\lambda_i$ is free by \cref{free rational curve lambda} and takes the attaching point
$b_0\in C_i$ to $l$. Let $C_*\simeq \mathbb P^1$. It forms  a comb $C_0$ by attaching each $C_i$ at $b_0\in C_i$  to a distinct point of $C_*$. We call $C_*$ the handle and the three curves $C_i$ the teeth. We define
\[
 \lambda_0:C_0\rightarrow M_{1,0},
\]
with $\lambda_0|_{C_*}$ constant equal to $l$. Choose $d$ distinct  smooth points on each
tooth, away from its node, and let $Z_0$ be their sum.
Set $L_0=\mathcal O_{C_0}(Z_0)$. Then
$L_0|_{C_*}\simeq\mathcal O_{C_*},
L_0|_{C_i}\simeq\mathcal O_{C_i}(d).$
Consider the two vector bundles
\[
\mathcal F_0
=
\lambda_0^*\mathcal E\otimes L_0^{-1},
 D_0
=
\lambda_0^*\mathcal D\otimes L_0.
\]
Since $\mathcal F_0$ is trivial on every irreducible
component of $C_0$, we have $ \mathcal F_0\simeq\mathcal O_{C_0}^{\oplus2}.$

On each tooth, $ D_0|_{C_i}$ is isomorphic
to $D_f$ and its positive subspace at the node is $g_i(D_f^{>0})_{b_0}$.
On the handle we have $D_0|_{C_*} \simeq V\otimes\mathcal O_{C_*}.$ A section of $ D_0^\vee$ is therefore constant
on the handle, with value $\varphi\in V^\vee$.
On a tooth its value at the node must annihilate
the positive subspace. Hence by \cref{three components} we have 
$\varphi\in
\bigcap_{i=1}^3(g_i(D^{>0}_f)_{b_0})^\perp=0$
and therefore
\[
H^0(C_0, D_0^\vee)=0.
\]

The restriction of $\lambda_0^*T_{ M_{1,0}}$
to each tooth is globally generated, and its
restriction to the handle is trivial.
The normalization sequence therefore gives $H^1(C_0,\lambda_0^*T_{ M_{1,0}})=0.$
Hence a smoothing of the marked genus-zero curve
$C_0$ lifts to a deformation of $\lambda_0$ and we obtain
\[
\rho:\mathcal B\rightarrow\Delta,
\Lambda:\mathcal B\rightarrow M_{1,0},
\]
with central fibre $(C_0,\lambda_0)$ and smooth
general fibre $\mathcal B_t\simeq\mathbb P^1$. Here $\Delta$ is a disk. Extend the divisor $Z_0$ we obtain a divisor $\mathcal Z$ on $\mathcal B$. We put
\[\mathcal L=\mathcal O_{\mathcal B}(\mathcal Z),
\mathcal F
=
\Lambda^*\mathcal E\otimes\mathcal L^{-1},
\mathscr D
=
\Lambda^*\mathcal D\otimes\mathcal L.\]
For $t\neq0$, write $L_t=\mathcal L|_{B_t},\lambda_t=\Lambda|_{B_t}.$
We have
\[
\deg L_t=3d,
\deg(\mathcal F|_{B_t})=0.
\]
Since upper semicontinuity gives
$
H^1(
B_t,\mathcal F|_{B_t}(-1)
)=0$, we have $\mathcal F|_{B_t}
\simeq\mathcal O_{B_t}^{\oplus2}$. So $\lambda_t^*\mathcal E
\simeq L_t^{\oplus2}.$ Consequently, we have
\[
R_t=B_t\times_{ M_{1,0}}M_{1,1}\simeq
\mathbb P_{B_t}(
(\lambda_t^*\mathcal E)^\vee
)\simeq B_t\times\mathbb P^1.
\]
Fix a general $t\neq 0$, it induces $h:\mathbb P^1\times \mathbb P^1\rightarrow X$ of class $(1,3d)$. By definition  $\mathscr D|_{B_t}=D_h$. Since upper semicontinuity  gives $H^0(B_t,(\mathscr D|_{B_t})^\vee)=0$, we have $D_h$ is ample. So $h$ is a very twisting scroll and there is a very twisting surface of class $(a,3d)$ for any $a\in \mathbb Z_{>0}$ by \cref{very twisting surface}.

\end{proof}

\newpage

\section{Strong rational simple connectedness}
\subsection{Thresholds for rational simple connectedness}

\begin{definition}
We define the following numbers:
\[
\begin{aligned}
d_X(m)
&:=\min\bigl\{d\geq 1:\
\overline M_{0,m}(X,d)\rightarrow X^m
\text{ is dominant}\bigr\},\\
\delta_X(m)
&:=\min\bigl\{d\geq 1:\
\operatorname{ev}_{d,m}:M_{d,m}\rightarrow X^m
\text{ is dominant}\bigr\},\\
d_{m,X}^{\mathrm{opt}}
&:=\min\bigl\{D\ge \delta_X(m): \ev_{d,m} \text{has rationally
connected general fibers for every $d\ge D$} \bigr\}.\\
\end{aligned}
\]
\end{definition}
\begin{proposition}\label{thresholds two points}
We have the following assertions:\\
(i) When $X$ is homogeneous, we have $d_X(2)=\delta_X(2)=d_{2,X}^{\mathrm{opt}}$.\\
(ii) When $X$ is non-homogeneous, we have $\delta_X(2)=d_{2,X}^{\mathrm{opt}}=d_Y(2),d_X(2)\le \min\{\delta_X(2),d_Z(2)+2\}.$
\end{proposition}
\begin{proof}
When $X$ is homogeneous, it follows from \cite{BC}, Corollary 3.3. When $X$ is non-homogeneous, for general $x_1,x_2$ in the open $G$-orbit,
there are lines $L_i\subset X$ through $x_i$ meeting
$Z$ at general points $z_i$.  Joining $z_1,z_2$
by a genus-zero curve in $Z$ of degree $d_Z(2)$
and attaching $L_1,L_2$ produces a genus-zero
stable map of degree $d_Z(2)+2$ through $x_1,x_2$. Hence $d_X(2)\le \min\{\delta_X,d_Z(2)+2\}$

 Put $d\ge \delta_X(2),$  then $\ev_{d,2}:M_{d,2}\to X^2$
is dominant.  By the definition of the canonical component,
its dense open locus of smooth-domain maps with image in $U_Y$
also has dominant evaluation.  Recall that there is a projection $p_N:U_Y\to Y$. Composing  a map $f:\mathbb P^1\to U_Y$ with
$p_N$ preserves degrees because
$\mathcal O_X(1)|_{U_Y}\simeq p^*\mathcal O_Y(1)$.
It follows that
$\overline M_{0,2}(Y,d)\to Y^2$ is dominant,
so $d\geq d_Y(2)$ and we have $\delta_X(2)\ge d_Y(2)$.  Hence 
\[
d_{2,X}^{\operatorname{opt}}\ge \delta_X(2)\ge d_Y(2).
\]

Let $d\ge d_Y(2)$,  Using \cref{thresholds two points},(i) we know that a general fiber of $\ev^Y_{d,2}$ is rationally connected. Then applying \cref{lem:two-point-interpolation-N} and \cref{lem:vector-bundle-evaluation} we obtain that  $\ev^X_{d,2}$ is dominant and  a general fiber of $\ev^X_{d,2}$ is rationally connected. Hence  $d\ge d_{2,X}^{\operatorname{opt}}$ and so $d_Y(2)\ge d_{2,X}^{\operatorname{opt}}$. This completes the proof.
\end{proof}

\begin{example}
If $X$ is given by $(G,P_Y,P_Z)=(B_6,P_5,P_6)$, then $\delta_X(2)=d_Y(2)=6, d_Z(2)=3$,
so \[d_X(2)\leq5<6=\delta_X(2).\]
\end{example}
\begin{proposition}\label{thresholds for nonhomogeneous}
If $X$ is non-homogeneous, then $d_{m,X}^{\mathrm{opt}}\le \max\{D_Xm, d_{m,Y}^\mathrm{opt}\},$ where $D_X$ is given by \cref{positive pull back}.
\end{proposition}
\begin{proof}
Applying \cref{H^1 vanish for non-homogeneous} and \cref{lem:vector-bundle-evaluation} we get the result.
\end{proof}
\begin{remark}
When $X$ is homogeneous, if it is a cominuscule variety then $d^{\mathrm{opt}}_{3,X}=d_X(3)$ (see \cite{CP11b}, Theorem 0.2). But in general $d^{\mathrm{opt}}_{m,X}\neq d_X(m)$ when $m\ge 4$. See \cref{example} below.
Here we give a table of $d_X(2)$ when $X$ is homogeneous (see  \cite{CMP08}, Proposition 18 and \cite{Bar16} Corollary 7.12).
\[
\begin{array}{c|c}
\text{\rm Type of }G
&
d_{G/P_i}(2)
\\ \hline
A_n
&
\min\{i,n+1-i\}
\\[3pt]
B_n
&
\begin{cases}
2\left\lceil \dfrac{i}{2}\right\rceil,
   &1\le i\le n-1,\\[5pt]
\left\lceil \dfrac n2\right\rceil,
   &i=n
\end{cases}
\\[12pt]
C_n
&
i
\\[3pt]
D_n
&
\begin{cases}
2\left\lceil \dfrac{i}{2}\right\rceil,
   &1\le i\le n-2,\\[5pt]
\left\lfloor \dfrac n2\right\rfloor,
   &i=n-1,n
\end{cases}
\\[12pt]
E_6
&
(2,2,4,6,4,2)
\\[3pt]
E_7
&
(2,5,6,8,7,4,3)
\\[3pt]
E_8
&
(4,8,10,14,12,8,6,2)
\\[3pt]
F_4
&
(2,6,4,2)
\\[3pt]
G_2
&
(2,2)
\end{array}
\]

\end{remark}

\begin{example}\label{example}

Let $X=\mathbb Q^3\subset \mathbb P^4$
be a smooth quadric threefold. Let $x_1,x_2,x_3,x_4\in \mathbb Q^3$
be four general points. Since they are linearly independent, their
linear span is a hyperplane $L:=\langle x_1,x_2,x_3,x_4\rangle\simeq \mathbb P^3 \subset \mathbb P^4.$ For a general choice of the four points, \(L\) is not tangent to
$\mathbb Q^3$, and hence $S:= \mathbb Q^3\cap L\cong \mathbb P^1\times \mathbb P^1$ is a smooth quadric surface.  We have $\mathcal O_{\mathbb Q^3}(1)|_S\simeq \mathcal O_S(1,1). $

Since the four general points \(x_1,\ldots,x_4\) span a
\(\mathbb P^3\), no connected curve of degree at most \(2\) can contain
all four of them. Hence $d_X(4)\geq 3.$ On the other hand,  a general member of  the linear systems $|\mathcal O_S(1,2)|$ and $|\mathcal O_S(2,1)|$ is $\mathbb{P}^1$ and $h^0(S,\mathcal I_{\{x_1,x_2,x_3,x_4\}}\otimes \mathcal O_S(1,2))= h^0(S,\mathcal I_{\{x_1,x_2,x_3,x_4\}}\otimes \mathcal O_S(2,1) )=2$. Therefore $d_X(4)\leq3$,
and consequently $d_X(4)=3$. 

We now study the fiber $F= \ev_{3,4}^{-1}(x_1,x_2,x_3,x_4).$ where $\ev_{3,4}: M_{3,4}\to X^4$ is the evaluation map. For every stable map $[f:(C,p_1,p_2,p_3,p_4)\to \mathbb Q^3]\in F$, the image is totally contained in $L:=\langle x_1,x_2,x_3,x_4\rangle$. Thus \(f\) factors uniquely as
$ C\xrightarrow{\widetilde f}S\hookrightarrow \mathbb Q^3.$  Define
$ F_{1,2}
:=
\left\{
[f]\in F\mid
\widetilde f_*[C]=(1,2)
\right\} 
$ and $
F_{2,1}
:=
\left\{
[f]\in F\mid
\widetilde f_*[C]=(2,1)
\right\}.
$
Then $F=F_{1,2}\sqcup F_{2,1}.$ So $F$ is disconnected and therefore is not rationally connected.
\end{example}

\begin{lemma}\label{extra mark dominance}
Let $X$ be homogeneous and let $m\geq3$. Then $d_X(m)\le (m-1)d_X(2)$.   In particular, let $d\ge (m-1)d_X(2)$ and write $\ev_{d,m}=(\ev_1,...,\ev_m)$.  Then for a general point $(x_1,\ldots,x_{m-1})\in X^{m-1}$, evaluation at the remaining marked
point gives a dominant morphism
\[
  \operatorname{ev}_1:
  \operatorname{ev}_{2,\ldots,m}^{-1}(x_1,\ldots,x_{m-1})
  \rightarrow X.
\]
\end{lemma}

\begin{proof}
Put $d\ge (m-1)d_X(2)$. The proper dominant morphism $\operatorname{ev}_{d_X(2),2}$ is
surjective.  Given $q,x_1,\ldots,x_{m-1}\in X$, choose a two-pointed
stable map of degree $d_X(2)$ joining $q$ to each $x_i$.
Attach their markings over $q$ to a contracted component with one
additional marking over $q$.  This contracted component has $m$
special points and is stable.  The resulting stable map has degree
$(m-1)d_X(2)$ and the required marked images.  Attach
$d-(m-1)d_X(2)$ further lines to obtain exactly degree $d$.
This proves the assertion.
\end{proof}

\begin{theorem}\label{criterion}
Let $X$ be homogeneous. Assume the following:
\begin{enumerate}
    \item $X$ has a very twisting scroll $\mathbb{P}^1\times\mathbb{P}^1$ of class $(1,c)$ for some $c\in\mathbb Z_{>0}$.
    \item There exists $d_0\in \mathbb{Z}_{>0}$ such that $X$ has twisting surfaces $\mathbb{P}^1\times\mathbb{P}^1$ of class $(1,d)$ for every  $d\ge d_0$.
\end{enumerate}
Then $X$ is strongly rationally simply connected. Moreover we have 
\[
d^{\mathrm{opt}}_{m,X}\le \max\{c+1,d_X(2)\}(m-1)+d_X(2)+d_0.
\]
\end{theorem}
\begin{proof}
By \cref{basic properties of twisting surfaces}, part 3 and the assumptions we know that there exists a $(m-1)$-twisting scroll of class $(1,e)$ for each $e\ge d_0+(m-2)c$. We choose 
\[
d_{m}=\max\{c+1,d_X(2)\}(m-1)+d_X(2)+d_0,m\ge 1.
\]
 Hence  $d_2\ge d_X(2)$. Put $d\ge d_2$, by \cref{thresholds two points} (i)  we know that a general fiber of \[\ev_{d,2}: M_{d,2}\to X^2\] is rationally connected. Now we do an induction on $m$.  Assume $d\ge d_m$.
 Fix a general point $(p_1, \dots, p_{m-1})\in  X^{m-1}$. By the induction hypothesis, the fiber  $\ev^{-1}(p_1, \dots, p_{m-1})$ of $\ev: M_{(d-d_X(2)) , (m-1)} \to X^{m-1}$ is rationally connected since $d-d_X(2)\ge d_{m-1}$. We may consider the composition $E: M_{(d-d_X(2)), m} \to M_{(d-d_X(2)), (m-1)} \to X^{m-1}$ where the first map forgets the first marked point and the second map is the evaluation map. A general fiber of this composition is also rationally connected by \cite{GHS03}, Corollary 1.3. We then conclude that a fiber over $E^{-1}(p_1, \dots, p_{m-1})$ is rationally connected as well. 
Now we consider
\[
\ev_\Delta:M_{d_X(2) , 2} \times_{X} M_{d-d_X(2), m} \rightarrow X^m.
\]
The space $\ev_{\Delta}^{-1}(p, (p_1, \dots, p_{m-1}))$ projects onto $E^{-1}(p_1, \dots, p_{m-1})$.  The fiber of this projection is the space of rational curves of degree $d_X(2)$ through $p$ and a  general point in $X$. By \cref{extra mark dominance} we know that $p$ may be taken to be a general point in $X$. Hence a general fiber of  $\ev_{\Delta}^{-1}(p, (p_1, \dots, p_{m-1}))\rightarrow E^{-1}(p_1, \dots, p_{m-1})$ is rationally connected by \cref{thresholds two points} (i). So $F'=\ev_{\Delta}^{-1}(p, (p_1, \dots, p_{m-1}))$ is rationally connected.
Let $F=\ev_{d,m}^{-1}(p,p_1,...,p_{m-1})$, then $F'\subset F$.   By \cref{breaking curves}, \cref{gluing small components} we know that a  general point of $F$ is contained in a rational curve on $F$ intersecting $F'$ at a smooth point of $F$.  So by \cref{rational quotient lemma} we obtain that $F$ is rationally connected. 
\end{proof}

\subsection{Constructing enough very twisting scrolls on homogeneous $X$}

\begin{proposition}\label{Homogeneous spaces have twisting scrolls}
Let $X=G/P_i$ be a  homogeneous space with $\mathcal O_X(1)=G\times^{P_i}\mathbb C_{-\omega_i}$
and assume that $\dim X\ge 2$. Suppose moreover that $X\neq G_2/P_2, C_{2m+1}/P_{2m+1},m\ge 0.$ Then there exists $d_0$ such that $X$ has a very twisting scroll of class $(1,d)$ when $d\ge d_0$.
\end{proposition}

\begin{proof}
By \cref{basic properties of twisting surfaces} it suffices to prove there exist two very twisting scrolls $\mathbb{P}^1\times \mathbb{P}^1$ on $X$ of classes $(1,p_1), (1,p_2)$ such that $p_1$ and $p_2$ are coprime. The $C_{2m+1}$ case will be treated next.  Define the opposition involution on indices of roots by
\[
w_0(\alpha_i)=-\alpha_{i^*},
w_0(\omega_i)=-\omega_{i^*}.
\]
Let $\eta^\vee=\sum_{j=1}^r c_j\omega_j^\vee$  be a strictly dominant integral cocharacter.  For the special rational curve $\sigma_\eta:\mathbb P^1\rightarrow \mathcal C $ constructed from $\eta^\vee$,  by \cref{G_m-equivariant} we have
\[
\deg \sigma_\eta^*T_q
=
\left\langle
\alpha_i-w_0(\alpha_i),\eta^\vee
\right\rangle
=
\left\langle
\alpha_i+\alpha_{i^*},\eta^\vee
\right\rangle
=
c_i+c_{i^*}.
\]
Here, if $i=i^*$, the last expression means $2c_i$. Similarly,
\[
\deg
(p\circ\sigma_\eta)
=
\left\langle
\omega_i-w_0(\omega_i),\eta^\vee
\right\rangle
=
\left\langle
\omega_i+\omega_{i^*},\eta^\vee
\right\rangle.
\]

Assume that $c_i+c_{i^*}\equiv 0\pmod 2$. Then the associated ruled surface has even Hirzebruch type and
can be deformed to $\mathbb P^1\times\mathbb P^1$ with class $(1,d)$ (see \cref{deformation of R} and \cref{remark on degree of R}),
where 
\[d=
\langle
\omega_i+\omega_{i^*},\eta^\vee
\rangle
-
\frac{1}{2}
\left\langle
\alpha_i+\alpha_{i^*},\eta^\vee
\right\rangle.
\]
Define the lattice
\[
\Lambda_i
:=
\left\{
\sum_j a_j\omega_j^\vee
\;\middle|\;
a_i+a_{i^*}\equiv 0\pmod 2
\right\}.
\]
If $i=i^*$, this condition is automatic.  Define an integral linear
form
\[
L_i:\Lambda_i\longrightarrow\mathbb Z
\]
by
\[
L_i(\eta^\vee)
=
\left\langle
\omega_i+\omega_{i^*},\eta^\vee
\right\rangle
-
\frac{1}{2}
\left\langle
\alpha_i+\alpha_{i^*},\eta^\vee
\right\rangle.
\]
A direct computation gives 
\[
L_i(\Lambda_i)=
\begin{cases}
2\mathbb Z,&X=C_{2m+1}/P_{2m+1}\\
3 \mathbb Z,& X=G_2/P_2\\
\mathbb Z,& else.
\end{cases}
\]
Indeed, when $X=C_{2m+1}/P_{2m+1}$, let $\eta^\vee=\sum_{j=1}^{2m+1}c_j\omega_j^\vee. $
Then
\[
L(\eta^\vee)=\left\langle 2\omega_{2m+1},\eta^\vee \right\rangle
-c_{2m+1}=
2c_1+4c_2+\cdots
+4m\,c_{2m}
+2m\,c_{2m+1},
\]
which is always even.
When $X=G_2/P_2,$ let $\eta^\vee=c_1\omega_1^\vee+c_2\omega_2^\vee$.
Then we have 
\[
L(\eta^\vee)=
\left\langle
\omega_2-w\omega_2,\eta^\vee
\right\rangle
-
\frac12
\left\langle
\alpha_2-w\alpha_2,\eta^\vee
\right\rangle=\left\langle
6\alpha_1+3\alpha_2,\,
c_1\omega_1^\vee+c_2\omega_2^\vee
\right\rangle=3(2c_1+c_2).
\]
So we have $L(\Lambda)=3\mathbb Z.$

When $X\neq G_2/P_2, C_{2m+1}/P_{2m+1}$ there exists $\delta_i^\vee\in\Lambda_i$ such that $L_i(\delta_i^\vee)=1.$ Denote $\omega_i^\vee$ by $\epsilon_i^\vee$ (otherwise the table will be out of screen). For the classical groups one may take 
\[
\begin{array}{c|c|c}
\text{type}&i&\delta_i^\vee\\ \hline
A_n&i=1,n&\epsilon^\vee_1+\epsilon^\vee_n\\
A_n&2\le i\le n-1&\epsilon^\vee_1\\ \hline
B_n&i=1,n&\epsilon^\vee_1\\
B_n&2\le i\le n-1&\epsilon^\vee_i-\epsilon^\vee_{i-1}\\ \hline
C_n&i=1&\epsilon^\vee_1\\
C_n&2\le i<n&\epsilon^\vee_i-\epsilon^\vee_{i-1}\\
C_{2m}&i=2m&(1-m)\epsilon^\vee_1+\epsilon^\vee_{2m}\\ \hline
D_n&i=1,n-1,n&\epsilon^\vee_1\\
D_n&2\le i\le n-2&\epsilon^\vee_i-\epsilon^\vee_{i-1}.
\end{array}
\]
For the exceptional groups the following choices work:
\[
\begin{array}{c|c}
\text{type}&
(\delta_1^\vee,\ldots,\delta_r^\vee)\\ \hline
E_6&
\left(
-\epsilon^\vee_2+\epsilon^\vee_5,\,
-\epsilon^\vee_1+\epsilon^\vee_2,\,
-\epsilon^\vee_1+\epsilon^\vee_2,\,
-\epsilon^\vee_1-\epsilon^\vee_2+\epsilon^\vee_4,\,
-\epsilon^\vee_1+\epsilon^\vee_2,\,
-\epsilon^\vee_2+\epsilon^\vee_5
\right)
\\[1mm]
E_7&
\left(
-\epsilon^\vee_1+\epsilon^\vee_6,\,
-\epsilon^\vee_3+\epsilon^\vee_5,\,
-\epsilon^\vee_3+\epsilon^\vee_5,\,
-\epsilon^\vee_3+\epsilon^\vee_4-\epsilon^\vee_7,\,
-\epsilon^\vee_2+\epsilon^\vee_6,\,
-\epsilon^\vee_2+\epsilon^\vee_6,\,
-\epsilon^\vee_1+\epsilon^\vee_2
\right)
\\[1mm]
E_8&
\left(
-\epsilon^\vee_1+\epsilon^\vee_7,\,
\epsilon^\vee_2-\epsilon^\vee_3+\epsilon^\vee_8,\,
\epsilon^\vee_2-\epsilon^\vee_3+\epsilon^\vee_8,\,
-\epsilon^\vee_4+\epsilon^\vee_6+\epsilon^\vee_7,\,
-\epsilon^\vee_4+\epsilon^\vee_5+\epsilon^\vee_8,\,
\epsilon^\vee_3-\epsilon^\vee_6,\,
\epsilon^\vee_2-\epsilon^\vee_7,\,
\epsilon^\vee_1-\epsilon^\vee_8
\right)
\\[1mm]
F_4&
\left(
-\epsilon^\vee_1+\epsilon^\vee_4,\,
\epsilon^\vee_1+\epsilon^\vee_2-\epsilon^\vee_3,\,
-\epsilon^\vee_1+\epsilon^\vee_3-\epsilon^\vee_4,\,
-\epsilon^\vee_1+\epsilon^\vee_4
\right)
\\[1mm]
G_2&
\left(
\epsilon^\vee_1-\epsilon^\vee_2,\,
\text{---}
\right).
\end{array}
\]

Now put $\eta_0^\vee:=\sum_{j=1}^r\omega_j^\vee$.  Choose $N\gg0$ and define 
\[\eta_1^\vee = 2N \eta_0^\vee+\delta_i^\vee, \eta_2^\vee= 2N \eta_0^\vee+3\delta_i^\vee.\]
Clearly $\eta_1^\vee,\eta_2^\vee \in \Lambda_i$.  For $N$
sufficiently large both $\eta_1^\vee$ and $\eta_2^\vee$ are strictly
dominant. Let
\[
\begin{aligned}
p_1
&=
L_i(\eta_1^\vee)
= 2N L_i(\eta_0^\vee)+1,
p_2 = L_i(\eta_2^\vee)=2N L_i(\eta_0^\vee)+3.
\end{aligned}
\]
Then $X$ has two very twisting scrolls of class $(1,p_1),(1,p_2)$ with
$\gcd(p_1,p_2)
= \gcd(p_1,2)
= 1$ since $p_1$ is odd.
This proves the result in every case except $G_2/P_2$ and
$C_{2m+1}/P_{2m+1}$.
\end{proof}

\begin{proposition}\label{LG}
Let $X=C_{2m+1}/P_{2m+1}=LG(n,V),n=2m+1\geq 3,$ where $(V,\omega)$ is a symplectic vector space of dimension $2n$. Then $X$ admits a $1$-twisting scroll of class (1,1).
In particular, $X$ admits a $1$-twisting scroll of class $(1,p)$ for each $p\ge 1$.
\end{proposition}

\begin{proof}
We give an explicit construction using the universal bundles describing
pointed lines on the Lagrangian Grassmannian from \cite{DJS06b}.

Choose a symplectic orthogonal decomposition $V=(A\oplus A^\vee)\perp W_1\perp W_2,$
where $\dim A=n-2,\dim W_1=\dim W_2=2,$ and both $W_1$ and $W_2$ are symplectic planes.  On $A\oplus A^\vee$ we use the standard symplectic form
\[
\omega\bigl((a,\varphi),(a',\varphi')\bigr)
=
\varphi'(a)-\varphi(a').
\]
Thus $A\subset A\oplus A^\vee$ is Lagrangian.

Set $B:=\mathbb P(W_1)\simeq\mathbb P^1$.   Fix a line $L_2\subset W_2.$ Define vector bundles on $B$ by
\[
\begin{aligned}
E_{n-1}
&:=
(A\otimes\mathcal O_B)\oplus\mathcal O_B(-1),\\
E_n
&:=
(A\otimes\mathcal O_B)
\oplus\mathcal O_B(-1)
\oplus(L_2\otimes\mathcal O_B),\\
    E_{n+1}
&:=E_{n-1}^{\perp}=
(A\otimes\mathcal O_B)
\oplus\mathcal O_B(-1)
\oplus(W_2\otimes\mathcal O_B).
\end{aligned}
\]
 For each $b=[\ell_1]\in B$, the set
\[
\left\{
U\in LG(n,V)
\ \middle|\
(E_{n-1})_b\subset U\subset (E_{n+1})_b
\right\}
\]
is a  line in $LG(n,V)$.    Hence the flag
\[
E_{n-1}\subset E_n\subset E_{n+1}
\]
defines a morphism
\[
\zeta:B\longrightarrow M_{0,1}(X,1)
\]
parametrizing pointed lines. The ruled surface associated with this family is
\[
\Sigma
=
\mathbb P_B(E_{n+1}/E_{n-1})
=
\mathbb P_B(W_2\otimes\mathcal O_B)
\simeq
\mathbb P(W_1)\times\mathbb P(W_2)
\simeq
\mathbb P^1\times\mathbb P^1.
\]
Let $\pi:\Sigma\rightarrow B$ be the first projection.  The corresponding morphism to $X$ is
\[
f:\Sigma\rightarrow LG(n,V),
\qquad
f([\ell_1],[\ell_2])
=
A\oplus\ell_1\oplus\ell_2.
\]

Clearly $\Sigma$ is a scroll of class $(1,1)$. We now verify that it is $1$-twisting.  Let $\mathcal U$ be the tautological rank $n$ vector bundle of subvector spaces over $X$.  We have  $T_X\simeq Sym^2(\mathcal U^\vee)$ and  $f^*\mathcal U^\vee
\simeq
\mathcal O_\Sigma^{\oplus(n-2)}
\oplus
\mathcal O_\Sigma(1,0)
\oplus
\mathcal O_\Sigma(0,1),$
 therefore
\[
\begin{aligned}
f^*T_X
\simeq{}&
\mathcal O_\Sigma^{\oplus\binom{n-1}{2}}
\oplus
\mathcal O_\Sigma(1,0)^{\oplus(n-2)}
\oplus
\mathcal O_\Sigma(0,1)^{\oplus(n-2)}
\\
&\oplus
\mathcal O_\Sigma(2,0)
\oplus
\mathcal O_\Sigma(1,1)
\oplus
\mathcal O_\Sigma(0,2).
\end{aligned}
\]
Recall that  $ N_{(\pi,f)}
=
\operatorname{Coker}
\left(
T_\Sigma
\rightarrow
\pi^*T_B\oplus f^*T_X
\right).
$
In this case it is easy to see
\[
N_{(\pi,f)}
\simeq
\operatorname{Coker}
\left(
T_{\Sigma/B}\rightarrow f^*T_X
\right).
\]
where  $T_{\Sigma/B}\simeq\mathcal O_\Sigma(0,2).$
So we have
\[
\begin{aligned}
N_{(\pi,f)}
\simeq{}&
\mathcal O_\Sigma^{\oplus\binom{n-1}{2}}
\oplus
\mathcal O_\Sigma(1,0)^{\oplus(n-2)}
\oplus
\mathcal O_\Sigma(0,1)^{\oplus(n-2)}
\\
&\oplus
\mathcal O_\Sigma(2,0)
\oplus
\mathcal O_\Sigma(1,1).
\end{aligned}
\]
We obtain that 
\[
\begin{aligned}
N_{(\pi,f)}(-F'-F)
\simeq{}&
\mathcal O_\Sigma(-1,-1)^{\oplus\binom{n-1}{2}}
\oplus
\mathcal O_\Sigma(0,-1)^{\oplus(n-2)}
\\
&\oplus
\mathcal O_\Sigma(-1,0)^{\oplus(n-2)}
\oplus
\mathcal O_\Sigma(1,-1)
\oplus
\mathcal O_\Sigma.
\end{aligned}
\]
Hence\[
H^1\left(
\Sigma,
N_{(\pi,f)}(-F'-F)
\right)=0.
\]
By \cref{basic properties of twisting surfaces}, part 2 we know that $X$ has a twisting scroll of class $(1,p)$ for every $p\ge 1.$
\end{proof}

\subsection{Exceptional case: $G_2/P_2$}
In this section we assume $X=G_2/P_2$. 

\begin{proposition}\label{less}
Every twisting scroll $\Sigma=\mathbb P^1\times \mathbb P^1$ in $X$ has class $(1,p)$ where $3|p.$
\end{proposition}

\begin{proof}

In this case the evaluation and forgetful morphisms are the two natural
projections
\[
\begin{tikzcd}
& \mathcal C=G_2/B
\arrow[dl,"q"']
\arrow[dr,"p=\operatorname{ev}"] &\\
Q=G_2/P_1 && X=G_2/P_2.
\end{tikzcd}
\]
Their relative tangent bundles are the line bundles
\[
T_q\simeq  L_{\alpha_2},
T_p=T_{\operatorname{ev}}\simeq  L_{\alpha_1}.
\]
Assume there is a twisting scroll $\Sigma=\mathbb P^1\times \mathbb P^1$ of class $(1,p)$ in $X$. The section of projection $\Sigma\to \mathbb P^1$ induces a morphism $\sigma:\mathbb P^1\to C=G_2/B$. We write $[\sigma]=a\alpha_1^\vee+b\alpha_2^\vee$. In this case $F'^2= \sigma^2 =\deg \sigma^*T_q$ (see \cite{D1}, Lemma 12.6). Since $\alpha_1$ is short and $\alpha_2$ is long, we have
\[
F'^2= \langle \alpha_2, [\sigma]\rangle= -3a+2b=0.
\]
So $3|b$. We know $b$ is degree of $\sigma$ in $X$ and hence $p=b$. 
\end{proof}

From \cref{less} we see $X$ does not satisfy conditions in  \cref{criterion}. To get a upper bound of $d_{m,X}^{\operatorname{opt}}$, instead of studying twisting scrolls we have a look at twisting surfaces ruled by conics. 
\begin{lemma}\label{DG2}
The rational curve $g:\mathbb P^1\rightarrow X$ defined by $\eta^\vee=\omega_2^\vee$ has degree $4$ and $g^*T_X$ is ample.
\end{lemma}

\begin{proof}
Degree of $g$ is given by the table in \cref{positive pull back}. It remains to prove that $g^*T_X$ is ample.
Since $T_X$ is globally
generated, we have  $H^1(\mathbb P^1,g^*T_X)=0.$ The pair $(g(0),g(\infty))$ is in the open $G_2$-orbit of $X\times X$ for the diagonal action.  Since $\mathfrak p_2+\mathfrak p_2^-=\mathfrak g_2,$
the natural evaluation map
\[
\mathfrak g_2\rightarrow
T_{g(0)}X\oplus T_{g(\infty)}X=\mathfrak g_2/\mathfrak p_2\oplus \mathfrak g_2/\mathfrak p_2^-
\]
is surjective. This evaluation map factors through
\[
\mathfrak g_2\rightarrow H^0(\mathbb P^1,g^*T_X)
\rightarrow
T_{g(0)}X\oplus T_{g(\infty)}X,
\]
so $H^0(\mathbb P^1,g^*T_X) \rightarrow T_{g(0)}X\oplus T_{g(\infty)}X$ is surjective. Applying cohomology to
\[
0\to g^*T_X(-2)
\to g^*T_X
\to T_{g(0)}X\oplus T_{g(\infty)}X
\to0
\]
gives
\[
H^1(\mathbb P^1,g^*T_X(-2))=0.
\]
Hence  $g^*T_X$ is ample.
\end{proof}
\begin{corollary}\label{H1 TX}
Fix a positive integer $k$ and $k$ general points $t_1,...,t_k$ in $Y$. Then for  every $d\ge 4k$, a general element $[g:\mathbb P^1\to X,t_1,...,t_k]\in \overline M_{0,d}(X,k)$  satisfies
\[
H^1(\mathbb P^1,g^*T_X(-t_1-\cdots-t_k))=0.
\]
Moreover, $\ev_{d,k}: M_{d,k}\rightarrow X^k$ is surjective.
\end{corollary}

\begin{proof}
Using the same argument as in \cref{H^1 vanish for non-homogeneous} we get the result. Since $\ev_{d,k}$ is proper, applying \cref{extra mark dominance} we obtain the surjectivity.
\end{proof}
\begin{proposition}\label{degree add 1}
Fix a positive integer $k$ and let $d\ge 4k$. If $\mathrm{ev}_{d,k}:M_{d,k}\to X^k$ has a  rationally connected general fiber, then $\mathrm{ev}_{d+1,k}$ has a  rationally
connected general fiber.
\end{proposition}
\begin{proof}
Let $(x_1,...,x_k)$ be a very general point of $X^k$ and define $Y_{e}:=\ev_{e,k}^{-1}(x_1,...,x_k)$. Let $B_e$ be the fiber of $(x_1,...,x_k)$ via the composition $M_{e,k+1}\to X^{k+1}\to X^k$. Then a general fiber of $B_d\rightarrow Y_d$ is  $\mathbb P^1$  and by  assumption and \cite{GHS03}, Corollary 1.3 we have $B_d$ is irreducible and  rationally connected. In $G_2/P_2$ case we  have $\mathcal C=G_2/B$ and $Q=G_2/P_1$. Let $Z_d:=B_d\times_X \mathcal C$, a general fiber of the projection $Z_d\to B_d$ is $\mathbb P^1$ and hence $Z_d$ is irreducible and  rationally connected. $Z_d$ is the space of a degree $d$ curve with $k$ marked points with an attached  one  line having no marked points. Hence there is a boundary map $Z_d\to Y_{d+1}$. We still denote the image by $Z_d$. By \cref{rational quotient lemma} we only need to prove that for a general stable map $[g:C\rightarrow X, t_1,...,t_k]\in Y_{d+1}$ there is a rational curve in $Y_{d+1}$ passing through $[g]$ and $[g_0:L\cup C_0\rightarrow X,t_1,...,t_k]\in Z_d\cap (Y_{d+1})_{sm}$.

Since $d\ge 4k$, setting $b=\left\lceil\frac d2\right\rceil$ , we have $2b-d\in \{0,1\},2d-3b\ge k-1$. Let $p:\mathcal C\to G_2/P_2$ be evaluation map  and $q: \mathcal C\to Q$ be the forgetful map. Since $\Pic(\mathcal C)\cong \mathbb Z p^*\mathcal O_X(1)\oplus \mathbb Z q^* \mathcal O_Q(1)$, we write $H_{m,n}=\Hom_{m,n}(\mathbb P^1,\mathcal C)$ where $m$ is $p^*\mathcal O_X(1)$ degree and $n$ is $q^*\mathcal O_Q(1)$ degree.  By \cref{less}, for every $\tau\in H_{d,b}$ we have 
\[
\tau^*T_p=\mathcal O_{\mathbb P^1}(2b-d),\tau^*T_q=\mathcal O_{\mathbb P^1}(2d-3b).
\]
Hence $H^1(\mathbb P^1,\tau^*T_q(-k))=0, H^1(\mathbb P^1,\tau^*T_p)=0$. Therefore the map
\[
u_d: H_{d,b}\to \Hom_d (\mathbb P^1, X), \tau\mapsto p\circ\tau
\]
is smooth and has open image. By assumption and \cref{H1 TX} we can choose $\tau$ such that $H^1(\mathbb P^1,f^*T_X(-t_1-\cdots-t_k))=0$ where $f=p\circ \tau$  and $t_1,...,t_k$ are $k$ marked points. Let $S=\mathbb P^1\times_Q\mathcal C$ be the smooth ruled surface induced by $\tau$. There is a  smooth section $E_\tau$ of $S\to \mathbb P^1$ induced by $\tau$ with $E_\tau^2=2d-3b$. Let $F$ be the fiber class and we write $F_{t_i}$ be the fiber over $k$ marked points on $E_\tau$. There is a restriction sequence
\[
0\rightarrow \mathcal O_S(F)\rightarrow \mathcal O_S(E_\tau+F)\otimes I_{t_1,..,t_k}\rightarrow \mathcal O_{E_\tau}(2d-3b+1-k)\rightarrow 0.
\]
Since $H^1(S,\mathcal O_S(F))=0$, the restriction \[H^0(S,\mathcal O_S(E_\tau+F)\otimes I_{t_1,..,t_k})\to H^0(E,\mathcal O_{E_\tau}(2b-d+1-k))\] is surjective. Hence there is a general smooth irreducible lift $\Gamma$ of $E_\tau$, $\Gamma\in|E_\tau+F|$ and it passes through $t_1,...,t_k$. Since $\Gamma\cdot F=1$, it is also a section. Write $\tau':\Gamma \rightarrow \mathcal C$, we have $\tau'\in H_{d+1,b}$. Moreover we have 
\[
q\circ\tau=q\circ\tau', \tau(t_i)=\tau'(t_i), 1\le i\le k.
\]

Now consider the map
\[
(v_d,\ev): H_{d,b}\to A:=\Hom_b(\mathbb P^1,Q)\times_{Q^k} \mathcal C^k, \tau\mapsto (q\circ \tau, \tau(t_1),...,\tau(t_k))
\]
The relative obstruction group at $\tau$ is $H^1(\mathbb P^1,\tau^*T_q(-k))=0$. Hence $(v_d,\ev)$ is smooth at $\tau$. There is a Cartesian square
\[
\begin{tikzcd}
H_{d,b}\times_A H_{d+1,b}
\arrow[r]
\arrow[d]
&
H_{d,b}
\arrow[d]
\\
H_{d+1,b}
\arrow[r]
&
A.
\end{tikzcd}
\]
We observe that $H_{d,b}\times_A H_{d+1,b}=\{(\tau_1,\tau_2)|q\circ\tau_1=q\circ\tau_2, \tau_1(t_i)=\tau_2(t_i), 1\le i\le k\}$. By base change we know the projection $H_{d,b}\times_A H_{d+1,b}\to H_{d+1,b}$ is smooth at $(\tau,\tau')$. Since $H^1(\mathbb P^1,\tau'^*T_p)=H^1(\mathbb P^1,\mathcal O(2b-d-1))=0$, we have the composition 
\[
H_{d,b}\times_A H_{d+1,b}\rightarrow H_{d+1,b}\rightarrow \Hom_{d+1}(\mathbb P^1,X)
\]
is smooth at $(\tau,\tau')$. So for a general $f\in \Hom_{d+1}(\mathbb P^1,X)$ we can find a compatible pair $(\tau,\tau')$ such that they induce the same ruled surface and $\Gamma=E_{\tau'}\in |E_\tau+F|$. 
Now choose a $t_0\in E_\tau$ which is different from $t_1,...,t_k$ and attach $F_0$ on $E_\tau$ at $t_0$. Write $[g_0:F_0\cup E_\tau\rightarrow X,t_1,...,t_k]$. The normalization sequence
\[
 0\rightarrow T_X|_{F_0}(-t_0)
 \rightarrow g_0^*T_X(-t_1-...-t_k)
 \rightarrow f^*T_X(-t_1-...-t_k)\rightarrow0
\]
therefore gives  $H^1(E_{\tau}\cup F_0,g_0^*T_X(-t_1-...-t_k))=0.$ Here we choose $g$ be a general element of $Y_{d+1}$, then there is $\tau'$ such that $p\circ \tau'=g$ and $[g_0]\in Z_d\cap (Y_{d+1})_{sm}$ by $H^1$ vanishing. A pencil in the linear system $|E_\tau+F|$ given by $\{\lambda g+\mu g_0|[\lambda:\mu]\in \mathbb P^1\}$ gives a rational curve on $Y_{d+1}$ passing through $[g]$ and $[g_0]$. This completes the proof.
\end{proof}

By \cref{very twisting scrolls on G/P_i} and \cref{very twisting surfaces of a} there is a very twisting surface $f:\mathbb P^1\times \mathbb P^1\rightarrow X$ of class $(2,3a)$ for some $a.$
\begin{proposition}\label{thresholds for G2P2}
$d_{m,X}^{\operatorname{opt}}\le (3a+2)m-6a-2.$
\end{proposition}
\begin{proof}
Let $e_m=(3a+2)m-6a-2$, we do an induction on $m$. When $m=2$, by \cref{thresholds two points} we have $d_{2,X}^{\operatorname{opt}}=e_2$.
Now assume $d_{m,X}^{\operatorname{opt}}\le e_{m-1}$. By \cref{basic properties of twisting surfaces} part 3, there is a $(m-1)$-twisting surface of class $(2,3a(m-2))$. Then by \cref{rational quotient lemma} and \cref{breaking curves}, to prove a general fiber of $\ev_{e_m,m}\rightarrow X^m$ is rationally connected, we only need to prove a general fiber of 
\[
\ev_{\Delta}: M_{2,2}\times_X M_{e_m-2,m}\rightarrow X^m
\]
is rationally connected. Since $e_m-2\ge e_{m-1}$ and $e_m\ge 2(m-1)$, applying \cref{extra mark dominance} and using the same argument as in \cref{criterion} we get the result. Since $e_m\ge 4m$, applying  \cref{degree add 1} we obtain that for every $d\ge e_m$, a general fiber of $\ev_{d,m}\rightarrow X^m$ is rationally  connected. Hence $d_{m,X}^{\operatorname{opt}}\le (3a+2)m-6a-2.$
\end{proof}

\subsection{Proof of the main theorem}
\begin{theorem}
Let $X$ be a smooth projective horospherical variety of Picard
number one over $\mathbb C$. There are constants $a_X\geq 1$ and
$b_X\geq 0$ such that, for every $m\geq 2$ and every
$d\geq a_Xm+b_X$, the evaluation morphism
\[
 \ev_{d,m}:M_{d,m}\rightarrow X^m
\]
on the canonical component is dominant with a rationally connected
general fiber. In particular, $X$ is strongly rationally simply
connected.
\end{theorem}
\begin{proof}
By \cref{criterion} and \cref{thresholds for G2P2} we know that 
$d_{m,X}^{\operatorname{opt}}$ is bounded by a affine linear function of $m$ when $X$ is homogeneous. By \cref{thresholds for nonhomogeneous}  the same holds when $X$ is non-homogeneous. This completes the proof.
\end{proof} 

\newpage

\section{Appendix A: Some properties  of twisting surfaces}
In this section I give detailed proofs of  results  from \cite{dJ} which is not published. Here we use notations as in Section 2.3.
\begin{lemma}\label{deformation of twisting surfaces}
Let $f:\Sigma=\mathbb P^1\times\mathbb P^1\to X$ be an $n$-twisting surface of class $(a,b)$.  Then
\[
 H^1(\Sigma,N_{(\pi,f)}(-F))=H^1(\Sigma,N_{(\pi,f)})=0
\]
and
\[
 H^1(\Sigma,f^*T_X(-F))=H^1(\Sigma,f^*T_X)=0.
\]
Furthermore, the restriction of $f$ to a general $F$-curve can be
deformed to a general point of its irreducible component of $\Hom_a(\mathbb P^1,X)$
by deforming $f$ through $n$-twisting surfaces.
\end{lemma}

\begin{proof}
By definition of twisting surfaces we have $f^*T_X$ is globally generated. Since we have an exact sequence
\begin{equation}\label{exact}
  0\rightarrow T_{\Sigma/\mathbb P^1}
   \rightarrow f^*T_X
   \rightarrow N_{(\pi,f)}
   \rightarrow 0,
\end{equation}
$N_{(\pi,f)}$ is globally generated. Choose a smooth effctive divisor $D\in |F'+(n-1)F|.$  We have $D\cdot F=1$. Since the sheaf $N_{(\pi,f)}|_D$ is globally generated, we have $H^1(D, N_{(\pi,f)}(-F)|_D)=0$.   So taking the long exact sequence of cohomology groups on 
\[
  0\rightarrow N_{(\pi,f)}(-F'-nF)
   \rightarrow N_{(\pi,f)}(-F)
   \rightarrow N_{(\pi,f)}(-F)|_D
   \rightarrow 0.
\]
gives $H^1(\Sigma,N_{(\pi,f)}(-F))=0.$ 
The exact sequence \[
  0\rightarrow N_{(\pi,f)}(-F)
   \rightarrow N_{(\pi,f)}
   \rightarrow N_{(\pi,f)}|_F
   \rightarrow 0
\]
and global generation of $N_{(\pi,f)}|_F$ then give
$H^1(\Sigma,N_{(\pi,f)})=0$. Now $T_{\Sigma/\mathbb P^1}\simeq\mathcal O_\Sigma(0,2)$, and hence
$H^1(\Sigma,T_{\Sigma/\mathbb P^1})
  =H^1(\Sigma,T_{\Sigma/\mathbb P^1}(-F))=0.$ So  the exact sequence (4.1) gives the two vanishings for $f^*T_X$.

Finally, the obstruction group of 
\[\Hom(\Sigma, X)\rightarrow \Hom_a(\mathbb P^1,X), f\mapsto f|_F\]
is $H^1(\Sigma,f^*T_X(-F))$ which is vanishing.  Hence the restriction map is dominant. Let $V$ be the irreducible component of  $\Hom_a(\mathbb P^1,X)$ containing $f|_F$. By upper semicontinuity there is a open neighborhood $U$ containing $f$ such that each $f'\in U$ is a $n$-twisting surfaces. Hence a general element of $V$ is the restriction to $F$ of an $n$-twisting surface
\end{proof}
\begin{lemma}\label{gluing twisting surfaces}
For $i=1,2$, let $f_i:\Sigma_i\simeq\mathbb P^1\times\mathbb P^1\longrightarrow X$
be an $n_i$-twisting surface of class $(a,b_i)$.  Assume that there are fibers
$F_i\subset\Sigma_i$ and an isomorphism $F_1\simeq F_2$ under which
$f_1|_{F_1}=f_2|_{F_2}$.  Then there exists an
$(n_1+n_2-1)$-twisting surface $\mathbb P^1\times \mathbb P^1$ with class $(a,b_1+b_2)$.
\end{lemma}

\begin{proof}
Glue $\Sigma_1$ and $\Sigma_2$ along $F_1\simeq F_2$ and denote the resulting
normal-crossing surface by
\[
  \Sigma_0=\Sigma_1\cup_F\Sigma_2.
\]
The bases are glued at the corresponding points, giving a nodal rational curve
$C_0$, a ruled morphism $\pi_0:\Sigma_0\to C_0$, and a morphism
$f_0:\Sigma_0\to X$. Define  $f_F:=f_1|_F=f_2|_F$.  There is an exact
sequence
\[
0\rightarrow f_0^*T_X
\rightarrow f_1^*T_X\oplus f_2^*T_X
\xrightarrow{\;\mathrm{res}_1-\mathrm{res}_2\;}
f_F^*T_X\rightarrow 0.
\]
By \cref{deformation of twisting surfaces} we have $H^1(\Sigma_i,f_i^*T_X(-F))=0,$ hence the restriction maps
\[H^0(\Sigma_i,f_i^*T_X)\rightarrow H^0(F,f_F^*T_X)\] are surjective.   Thus a section on either component with a prescribed value
at a point can be completed by a section on the other component having the
same restriction to \(F\).  If the point lies on \(F\), first choose a section
of \(f_F^*T_X\) with the prescribed value and lift it to both components.
Hence \(f_0^*T_X\) is globally generated.

There is an exact sequence
\[
  0\rightarrow f_1^*T_X(-F)
   \rightarrow f_0^*T_X
   \rightarrow f_2^*T_X
   \rightarrow 0.
\]
\cref{deformation of twisting surfaces} gives $H^1(\Sigma_1,f_1^*T_X(-F))=0,
  H^1(\Sigma_2,f_2^*T_X)=0,$ so $H^1(\Sigma_0,f_0^*T_X)=0$. Consider the projective family
\[
 \mathcal C=
 \{u_0v_0=t u_1v_1\}
 \subset\mathbb P^1_u\times\mathbb P^1_v\times\mathbb A^1_t.
\]
Its central fiber is $C_0$ and every noncentral fibre
is a smooth projective line. Let $\mathcal S=\mathcal C\times \mathbb P^1$. We have $f_0:\mathcal S_0\rightarrow X$.  Since $H^1(\Sigma_0,f_0^*T_X)=0$, after shrinking $\mathcal C$ we can extend $f_0$ to
  
  \[
 \begin{tikzcd}[column sep=large]
\mathcal S\arrow[r,"\mathcal F"]\arrow[d,"p"] & X \\
 \mathcal C
 \end{tikzcd}
\]
We have $\mathcal S_t=\mathbb P^1\times \mathbb P^1, t\neq 0.$
The morphism $(\pi_0,f_0)$ is finite on the central fiber, and quasi-finiteness is open, so $(\pi_t,f_t):=(p_t,\mathcal F_t)$ is quasi-finite. Since $\mathcal S_t$ is projective, we have $(\pi_t,f_t)$ is finite.  Since $f_0^*T_X$ is globally generated, by upper semicontinuity  we may assume for every $t\in \mathcal C$, we have $(\pi_t,f_t)$ is finite and $f_t^*T_X$ is globally generated  after shrinking $\mathcal C$.

Write $q: \mathcal S\rightarrow \mathbb P^1$ for the projection. Define $\mathcal N:= \coker( T_{\mathcal S/\mathcal C}\rightarrow \mathcal F^*T_X)$. Take
\[
 \mathcal L=
 \pi_{\mathcal S}^*\mathcal O_{\mathcal C}(-n_2,1-n_1)
 \otimes q^*
 \mathcal O_{\mathbb P^1}(-1),
\]
where $\mathcal O_{\mathcal C}(r,s)$ is restricted from
$\mathbb P^1_u\times\mathbb P^1_v$.  Then
\[
 \mathcal L|_{\Sigma_1}=\mathcal O_{\Sigma_1}(-F'-(n_1-1)F), \mathcal L|_{\Sigma_2}=\mathcal O_{\Sigma_2}(-F'-n_2F).
\]
Thus we have
\[
 0\rightarrow N_{(\pi_1,f_1)}(-F'-n_1F)
 \rightarrow(\mathcal N\otimes\mathcal L)|_{\Sigma_0}
 \rightarrow  N_{(\pi_2,f_2)}(-F'-n_2F)
 \rightarrow0.
\]
So $H^1(\Sigma_0,(\mathcal N\otimes\mathcal L)|_{\Sigma_0})=0$.  On a smooth fibre the degree of $\mathcal O_{\mathcal C}(-n_2,1-n_1)$ is
$-(n_1+n_2-1)$, so upper semicontinuity gives
\[
 H^1(\Sigma_t,
 N_{(\pi_t,f_t)}(-F'-(n_1+n_2-1)F))=0.
\]
Hence a general $(\pi_t,f_t)$ is an $(n_1+n_2-1)$-twisting surface of class $(a,b_1+b_2).$
\end{proof}
\begin{proposition}\label{basic properties of twisting surfaces}
\begin{enumerate}
    \item For $l \le n$, every $n$-twisting surface is also $l$-twisting.
     \item If there exists a $1$-twisting surface $\mathbb{P}^1\times \mathbb{P}^1$ of class $(a,b)$, then there exists a $1$-twisting surface $\mathbb{P}^1\times \mathbb{P}^1$ of class $(a,db)$ for every positive integer $d$.
    \item Assume there exists a $1$-twisting surface $\mathbb{P}^1\times \mathbb{P}^1$ of class $(a,b_1)$, and assume there exists a $2$-twisting surface of class $(a,b_2)$ Then for every positive integer $m$ and every nonnegative integer $r$, there exists an $m$-twisting surface $f_{m,r} : \mathbb{P}^1\times\mathbb{P}^1 \to X$ of class $(a, rb_1 + (m - 1)b_2)$.
\end{enumerate}
\end{proposition}
\begin{proof}
\emph{Part 1.}
Let
\[
  D=F_1+\cdots+F_{n-l}\in |(n-l)F|
\]
be a union of distinct general fibers.  There is an exact sequence
\[
  0\rightarrow  N_{(\pi,f)}(-F'-nF)
   \rightarrow  N_{(\pi,f)}(-F'-l F)
   \rightarrow  N_{(\pi,f)}(-F'-l F)|_D
   \rightarrow 0.
\]
On every component $F_i=\mathbb P^1$, we have $
  \mathcal O_\Sigma(-F'-l F)|_{F_i}
  \simeq \mathcal O_{\mathbb P^1}(-1).$
Since by definition $f^*T_X$ is globally generated,  $N_{(\pi,f)}|_{F_i}$ is globally generated, we have $ H^1(F_i,N_{(\pi,f)}(-F'-l F)|_{F_i})=0.$
The $n$-twisting vanishing therefore implies
\[
  H^1\bigl(\Sigma, N_{(\pi,f)}(-F'-l F)\bigr)=0.
\]
So $f$ is $l$-twisting.

\medskip
\noindent\emph{Part 2.}
We first prove that, for every $d\geq1$, there exists a $1$-twisting surface of class $(a,db)$.  The case $d=1$ is the hypothesis.  Suppose the assertion is known for $d-1$.  By \cref{deformation of twisting surfaces},  deform the original surface and the surface of class $(a,(d-1)b)$ so that one $F$-curve on each surface is the same general map of degree $a$. \cref{gluing twisting surfaces} produces a $1$-twisting surface of class $(a,db)$.

\medskip
\noindent\emph{Part 3.}
First construct an $m$-twisting surface of class $(a,(m-1)b_2)$.
For $m=2$ this is the given $2$-twisting surface.  If it has been constructed for $m=k\geq2$, \cref{deformation of twisting surfaces} and \cref{gluing twisting surfaces} give a
$(k+2-1)=(k+1)$-twisting surface of class $(a,kb_2)$.  Thus the construction works for every $m\geq2$. By Part 2 there is a $1$-twisting surface of class $(a,rb_1),r\ge 1$.  Still by \cref{deformation of twisting surfaces} and \cref{gluing twisting surfaces}, we obtain  a $(m+1-1)=m$-twisting surface of class $(a,rb_1+(m-1)b_2)$ when $r$ is a positive integer.
\end{proof}

\begin{lemma}\label{rational quotient lemma}
Let $Y$ be a proper  variety. We denote its smooth locus  by $Y_{sm}$. Let $Z\subset Y$ be a closed irreducible subvariety and suppose that
$Z\cap Y_{sm}$ is dense in $Z$.  Let
$\nu:\widetilde Y\to Y$ be a strong desingularization (i.e. $\nu^{-1}(Y_{sm})\cong Y_{sm})$ and
$q:\widetilde Y\dashrightarrow Q$ be its maximal rationally connected quotient (see \cite{Kol96},theorem 5.2).

If a general point of $Y$ lies on a rational curve meeting
$Z \cap Y_{sm}$, then $Y$ is irreducible and the strict transform $\widetilde Z=\overline{\nu^{-1}(Z\cap Y_{sm})}$ dominates $Q$. In particular, if $Z$ is rationally connected, then $Q$ is rationally connected. Conversely, if $\widetilde Z$ dominates $Q$, then a general point of $Y$ lies on a rational curve meeting $Z\cap Y_{sm}$. 
\end{lemma}

\begin{proof}
Let $Y_0$ be a irreducible component of $Y$ containing $Z$.  A rational curve through a general
point of a component $Y_i$ is contained in $Y_i$.  If it meets
$Z$ at a smooth point of $Y$, that point belongs to exactly one
irreducible component.  It follows that $Y_i=Y_0$.
Thus $Y$ is irreducible. For a very general $t\in Q$, there is a very general point $y\in Y_{sm}$  such that $q(\nu^{-1}(y))=t$. We denote $y'=\nu^{-1}(y)$. By assumption there is a rational curve $C\subset Y$ passing through $y$ such that $C\cap Z\cap Y_{sm} $ is not empty. Let $p\in C\cap Z\cap Y_{sm}$ and let $p'=\nu^{-1}(p)$. By the definition of MRC quotient, we know that the strict transform $C'$ is contained in $ q^{-1}(t)$.  Since $p'\in C'\cap \widetilde Z$, we know that $q(p')=t.$ Hence $\widetilde Z$ dominates $Q$. In particular, if $Z$ is rationally connected, then $Q=pt$ and hence $Y$ is rationally connected.

Conversely, if $\widetilde Z$ dominates $Q$, choose a general point
$y\in Y_{sm}$ and a general point $z\in\widetilde Z\cap Y_{sm}$ in the same fiber of $q$ , which is rationally connected. So $y$ and $z$ are joined by a rational curve. The image of the rational curve in $Y$ proves the assertion.

\end{proof}
In the following two lemmas we assume $X$ is homogeneous because of \cref{remark}.
\begin{lemma}\label{breaking curves}
 Assume that there exists an $m$-twisting surface $f:\Sigma=\mathbb{P}^1\times \mathbb{P}^1\to X$ of class $(e_1 , e_2)$. Denoting $e = e_2 + m e_1$. Let $(x_0,...,x_m)$ be a very general point in $X^{m+1}.$  Define
 \[
 \Delta^{m+1}_{d,e-d}:= Im(M_{d,2}\times_X M_{e-d,m+1}\rightarrow M_{e,m+1}), 1\le d\le e-1.
 \]
 Let
\[
  Y=(\ev_{e,m+1})^{-1}(x_0,\ldots,x_m),Z= \Delta^{m+1}_{e_1,e-e_1} \cap Y.
\]
Then for every general point in $Y$ there is a rational curve $\mathbb P^1\subset Y$ passing through it  and intersecting $Y_{sm}\cap Z$. In particular, if $Z$ is rationally connected, then $Y$ is rationally connected.

\end{lemma}
\begin{proof}
Let $U\subset M_{e,m+1}$ be the open smooth locus parametrizing unions of free curves. Then $\ev|_U:U\to X^{m+1}$ is dominant, generic smoothness implies that  there is an open set $V\subset X^{m+1}$ such that $\ev|_{\ev^{-1}(V)\cap U}: \ev^{-1}(V)\cap U \to V$ is smooth. We choose $(x_0,...,x_m)\in V$. 

A smooth divisor $C\in |F'+mF|$ has $f$-degree $e$.  Choose distinct general marked points $p_0,p_1,\ldots,p_m\in C.$ Since $f^*T_X$ is globally generated, we have $H^1(C,T_X|_C)=0$ and hence $[C,f|_C,p_0,...,p_m]$ is a smooth point of $\overline{M}_{0,m+1}(X,e).$ 
The $m$-twisting condition gives
\[
  H^1(\Sigma,N_{(\pi,f)}(-C))
  =H^1(\Sigma,N_{(\pi,f)}(-F'-mF))=0.
\]
Consequently the restriction map $H^0(\Sigma,N_{(\pi,f)})
  \rightarrow H^0(C,N_{(\pi,f)}|_C)$ is surjective. Consequently, after deforming the surface, the restriction to $C$ may be chosen to be a general member of  $M_{e,m+1}$. So we assume $[C,f|_C,p_0,...,p_m]$ is a general point of $Y$.   
  
Let $D_0\in|F'|$ be the member passing through $p_0$, and, for
$i=1,\ldots,m$, let $D_i\in|F|$ be the member passes through $p_i$.  For general
choices,
\[
  D=D_0+D_1+\cdots+D_m
\]
is a reduced comb, none of the marked points is a node, and both $C$ and $D$ lie
in $|F'+mF|$ and contain all the $p_i$. 
 All components of $D$ are free, so $D\in U\cap \ev^{-1}(V)$. Hence $D$ is a smooth point relative to $\ev$ and we obtain that $D$ is a smooth point in $Y$.
Let $s_C, s_D\in H^0(\Sigma, \mathcal O(F'+mF))$ be sections defining $C$ and $D$. The pencil $\{\lambda s_C+\mu s_D|[\lambda:\mu]\in \mathbb P^1\}$ spanned by $C$ and $D$ passing through $p_0,...,p_m$ and gives a morphism
\[
  \mathbb P^1\rightarrow
  \overline M_{0,m+1}(\Sigma,F'+mF)
\]
contained in one fiber of the evaluation morphism to $\Sigma^{m+1}$.  Composing with $f$ gives a rational curve in $Y$ passing through $C$ and $D$.

Choose the tooth $D_1$.  Mark it by $p_1$ and by its attaching point
$q_1=D_0\cap D_1$.  The remaining curve
\[
  D_0+D_2+\cdots+D_m
\]
is marked by $q_1$ and by the other $m$ exterior marked points. 
Thus, after merely reordering the exterior marked points, the comb $D$ belongs to
the image of
\[
  M_{e_1,2}\times_{X}M_{e-e_1,m+1}
  \longrightarrow M_{e,m+1}.
\]
Here $\ev_i$ means the evaluation morphism at $i$-th marked point. Hence $D\in Z$ and we have $D\in Z\cap Y_{sm}$. This proves the first assertion.  Clearly $Z\cap Y_{sm}$ is dense in $Z$. Applying  \cref{rational quotient lemma} we obtain the second assertion.
\end{proof}

\begin{lemma}\label{gluing small components}
 Let $m, e'_1, e''_1$ and $e$ be nonnegative integers such that $e \ge e'_1 + e''_1$. Assume that for both $(c, c_1) = (e, e'_1)$ and $(c, c_1) = (e - e'_1, e''_1)$, the evaluation map 
\[
\ev_{c,m+1} : M_{c , m+1}  \to X^{m+1}
\]
is surjective and a general point of a general fiber of $\ev_{c,m+1}$
is contained in a rational curve in the fiber intersecting $\Delta^{m+1}_{c_1,c-c_1}$ in a smooth point of the fiber . Then a general point of a general fiber of 
\[
\ev_{e,m+1} : M_{e , m+1}  \to X^{m+1}
\]
is contained in a rational curve in the fiber intersecting $\Delta^{m+1}_{e_1'+e_1'',e-e_1'-e_1''}$ in a smooth point of the fiber .
\end{lemma}
\begin{proof}
Consider the three spaces
\begin{align*}
  Y_I&:=M_{e,m+1},\\
  Y_{II}&:=M_{e_1',2}
       \times_{X}
       M_{e-e_1',m+1},\\
  Y_{III}&:=M_{e_1',2}
       \times_{X}
       M_{e_1'',2}
       \times_{X}
       M_{e-e_1'-e_1'',m+1}.
\end{align*}
Their evaluation morphisms to $X^{m+1}$ are
\begin{align*}
  \ev_I
   &:=\ev,\\
  \ev_{II}
   &:=(\ev_1\circ pr_1,
             \ev_2\circ pr_2,\ldots,
             \ev_{m+1}\circ pr_2),\\
  \ev_{III}
   &:=(\ev_1\circ pr_1,
            \ev_2\circ pr_3,\ldots,
             \ev_{m+1}\circ pr_3).
\end{align*}
Here $\ev_i$ is the evaluation map at $i$-th marked point and $pr_i$ is the projection to $i$-th component.  Choose a sufficiently general geometric point $ x =(x_0,\ldots,x_m)\in X^{m+1}.$
Let
\[
    F_I:=\ev_I^{-1}(x),
    F_{II}:=\ev_{II}^{-1}(x),
    F_{III}:=\ev_{III}^{-1}(x).
\]
For $J\in\{I,II,III\}$, choose a strong desingularization
\[
    \pi_J:\widetilde F_J\longrightarrow F_J
\]
and let
\[
    q_J:\widetilde F_J\dashrightarrow Q_J
\]
be its MRC fibration.  Thus $Q_J$ denotes the MRC quotient of
$\widetilde F_J$.

Glue the first two factors of $Y_{III}$.  Their degrees add to $e_1'+e_1''$.
Hence the image of $Y_{III}$ in $Y_I=M_{e,m+1}$ is contained in the
image of
\[
    M_{e_1'+e_1'',2}
    \times_{X}
    M_{e-e_1'-e_1'',m+1}
    \rightarrow
    M_{e,m+1}.
\]
Let $Z_{e_1'+e_1''} \subset F_I$ denote the intersection of this boundary image with $F_I$. Since the image of $F_{III}$ is contained in
$Z_{e_1'+e_1''}$, if we  assume there is a dominant map
\[
    Q_{III}\dashrightarrow Q_I,
\]
the strict transform of $Z_{e_1'+e_1''}$ in
$\widetilde F_I$ dominates $Q_I$. Then \cref{rational quotient lemma} proves the result.

Hence it suffices to prove there exist two dominant rational maps
\[
Q_{III}\dashrightarrow Q_{II}, Q_{II}\dashrightarrow Q_I.
\]
By the hypothesis for $(c,c_1)=(e,e_1'),$ \cref{rational quotient lemma} gives a dominant rational map $\widetilde F_{II}\dashrightarrow Q_I.$
The target $Q_I$ is not uniruled.  Hence, by the universal property
of the MRC quotient, this map is constant on a general fiber of $q_{II}$.
It therefore factors as $ F_{II} \dashrightarrow Q_{II} \dashrightarrow Q_I.$ The induced rational map $Q_{II}\dashrightarrow Q_I$ is dominant.

Let \[A:=M_{e_1',2}, B:=M_{e-e_1',m+1}, x'=(x_1,\ldots,x_m)\] and set \[A_{x_0}:=\ev_1^{-1}(x_0)\subset A, B_{x'}:=(\ev_2,\ldots,\ev_{m+1})^{-1}(x')\subset B.\]
Then $F_{II}=A_{x_0}\times_{\ev_2,X,\ev_1} B_{x'}.$ Recall that $pr_1:F_{II}\rightarrow A_{x_0}$ is the first projection which is surjective since $\ev_B:B\to X^{m+1}$ is surjective by assumption.
By generic flatness, there exists a dense open subset $U_{flat}\subset A_{x_0}$ such that $pr_1^{-1}(U_{flat}) \rightarrow U_{flat} $ is flat.
Since a general point $a\in A_{x_0}$ is a smooth point, we choose a point 
\[
a\in U_{flat}\cap (A_{x_0})_{sm}.
\]
Write $y:=\ev_2(a)=\ev_1(b).$ The scheme-theoretic fiber of $pr_1$ over $a$ is
\[
pr_1^{-1}(a)\cong \ev_B^{-1}(y,x_1,\ldots,x_m).
\]
Since $a$ is general, we have $(y,x_1,...,x_m)$ is a general point of $X^{m+1}$. We choose $b$ be a general point $\ev_B^{-1}(y,x_1,\ldots,x_m)$.  By the  hypothesis for $(c,c_1)=(e-e_1',e_1''),$ there is a rational curve
\[
R\subset
\ev_B^{-1}(y,x_1,\ldots,x_m)
\]
through $b$ which meets the required boundary at a smooth point $b_0\in\ev_B^{-1}(y,x_1,\ldots,x_m)$. Keeping $a$ fixed gives a rational
curve
\[
R'=\{a\}\times R\subset F_{II},
\]
intersecting $F_{III}$ at $(a,b_0)$. And we obtain that $(a,b_0)$ is a smooth point in $pr_1^{-1}(a)$.

Since $a\in U_{flat}$, the morphism $pr_1$ is flat at $(a,b_0)$.
Moreover, $(a,b_0)$ is a smooth point of the fiber $pr_1^{-1}(a)$.
Therefore, by the local criterion for smoothness (see \cite{Stacks}, Tag 01V9), $pr_1$ is smooth at
$(a,b_0)$. Since $A_{x_0}$ is smooth at $a$, it follows that $F_{II}$ is
smooth at $(a,b_0)$. Thus for a general point $(a,b)$, there is a rational curve passing through $(a,b)$ and $(a,b_0)\in (F_{II})_{sm}\cap F_{III}$. Hence \cref{rational quotient lemma} gives a dominant rational map $Q_{III}\dashrightarrow Q_{II}$.

\end{proof}

\newpage

\section{Appendix B: Twisting scrolls on non-homogeneous $X$}
In this section we construct very twisting scrolls on non-homogeneous horospherical varieties. When $X$ is non-homogeneous, recall that $p:U_Y=\Tot(N) \to Y$ is a $G$-equivariant vector bundle. For convenience we let $M_{1,Y}$ denote the moduli space of pointed lines $(l, x)$ in $Y$. Let $q_Y: M_{1,Y}\to M_{0,Y}$ be the forgetful morphism. Let $p_Y: M_{1,Y}\to Y$ be the evaluation map.  By cohomology and base change,  $(q_Y)_* p_Y^* N$ is a vector bundle  over $M_{0,Y}$ whose fiber over a line $[l]$ is the space of global sections $H^0(l, N|_l)$.  
Define
\[
M_{0,U}:= \Tot((q_Y)_*p_Y^*N), M_{1,U}:=\Tot(q_Y^*(q_Y)_* p_Y^* N).
\]
We know that $M_{1,U}$ is the space of pointed sections $(l, x, s)$ where $s \in H^0(l,N|_l)$.  We obtain that:\\
$\phi: M_{1,U} \to \Tot(p_Y^* N)$  is the adjunction map defined by $(l, x, s) \mapsto (l, x, s(x)).$\\
$p_y': M_{1,U} \to U_Y$ is the evaluation map $(l, x, s) \mapsto (x, s(x))$.\\
$q'_y: M_{1,U} \to M_{0,U}$ is the forgetful map $(l, x, s) \mapsto (l, s)$.\\
As a summary we have a commutative diagram:
\[
\begin{tikzcd}[row sep=large, column sep=large]
 & M_{1,U} \arrow[r, "q'_Y"] \arrow[d, "\pi" ] \arrow[dl, "\phi"'] & M_{0,U} \arrow[d,"\pi_0"] \\
\Tot(p_Y^*N) \arrow[r, "p'"] \arrow[d] & M_{1,Y} \arrow[r, "q_Y"] \arrow[d, "p_Y"] & M_{0,Y} \\
U_Y \arrow[r, "p"] & Y & 
\end{tikzcd}
\]
where the two squares are Cartesian.

\begin{lemma}\label{exact sequence}
We have a following exact sequence over $M_{1,Y}$:
\[0 \rightarrow \pi^* \ker(\phi) \rightarrow T_{p_Y'} \rightarrow \pi^* T_{p_Y} \to 0.\]
\end{lemma}
\begin{proof}
Let's have a look at the commutative diagram:

\[
\begin{tikzcd}
 M_{1,U} \arrow[r, "p_Y'"] \arrow[d, "\pi"] & U_Y \arrow[d, "p"]\\
M_{1,Y}\arrow[r, "p_Y"]& Y\\
\end{tikzcd}.
\]
Since $M_{1,U}$ is  the total space of a vector bundle over $M_{1,Y}$, there is an exact sequence of vector bundles over $M_{1,U}$:
\[0 \to \pi^*q_Y^*(q_Y)_* p_Y^* N \to T_{M_{1,U}} \to \pi^* T_{M_{1,Y}} \to 0.\]
Applying this to both $M_{1,U}$ and $U_Y$, the morphism $p_y'$ induces a commutative diagram of exact sequences:
\[
\begin{tikzcd}
0\arrow[r]& \pi^*q_Y^*(q_Y)_* p_Y^* N \arrow[r] \arrow[d, "\pi^*\phi"] & T_{M_{1,U}} \arrow[d,"dp_Y'"]\arrow[r]&\pi^*T_{M_{1,Y}}\arrow[r]\arrow[d,"\pi^*dp_Y"]&0\\
0\arrow[r]& \pi^*p_Y^*N\arrow[r]& p_Y'^*T_{U_Y}\arrow[r]& \pi^*p_Y^*T_Y\arrow[r]&0\\
\end{tikzcd}.
\]
By applying the snake lemma , we obtain the following exact sequence:

\[0 \rightarrow \pi^* \ker(\phi) \rightarrow T_{p_Y'} \rightarrow \pi^* T_{p_Y} \stackrel{\delta}{\rightarrow} \pi^* \text{coker}(\phi).\]

By cohomology and base change, the fiber of \(\phi\) at a point \((l,x)\in M_{1,Y}\) is the evaluation map $H^0(l,N|_l)\rightarrow N_x.$ Since \(N\) is globally generated, so is its restriction to every line \(l\subset Y\). Hence  $\phi$ is surjective. so we have the exact sequence:
\[0 \rightarrow \pi^* \ker(\phi) \rightarrow T_{p_Y'} \rightarrow \pi^* T_{p_Y} \to 0.\]
\end{proof}

Since $M_{1,U}$ is  the total space of a vector bundle over $M_{1,Y}$, a morphism $f:\mathbb{P}^1\to M_{1,Y}$ can be lifted to $f':\mathbb{P}^1\rightarrow M_{1,U}$  via a section of $f^*M_{1,U}\to \mathbb{P}^1$. We have the following lemma.
\begin{lemma}\label{very twisting nonhomogeneous}
 Consider the commutative diagram where the right square is Cartesian:
\[
\begin{tikzcd}[row sep=large, column sep=large]
 \mathbb P^1\arrow[r,"f'"]\arrow[dr,"f"]&M_{1,U} \arrow[r, "q'_Y"] \arrow[d, "\pi" ]  & M_{0,U} \arrow[d,"\pi_0"] \\
 &M_{1,Y} \arrow[r, "q_Y"] & M_{0,Y} \\
\end{tikzcd}
\]
and let
\[
\Sigma_Y
:=
\mathbb P^1\times_{q_Y\circ f,M_{0,Y},q_Y}M_{1,Y},
\Sigma_U
:=
\mathbb P^1\times_{q_Y'\circ f',M_{0,U},q'_Y}M_{1,U}
\]
\end{lemma}
be two ruled surfaces induced by $f$ and $f'$.  Assume $f^*T_{p_Y},f^*\ker \phi$ and $f^*T_{q_Y}$ are all ample. Then $\Sigma_Y$ is isomorphic to $\Sigma_U$ and they are very twisting scroll with a same class $(1,d)$.
\begin{proof}
In a Cartesian square, the relative tangent bundle of the pullback is the pullback of the relative tangent bundle. Thus we have $T_{q'_Y} \simeq \pi^* T_{q_Y}$. Since  $\pi \circ f' = f$, we obtain that
\[f'^* T_{q'_Y} \simeq f^* T_{q_Y}.\]
We pull back the exact sequence in \cref{exact sequence} by $f'$ and we  obtain
\[
0 \rightarrow f^* \ker(\phi) \rightarrow f'^*T_{p_Y'} \rightarrow f^* T_{p_Y} \to 0.
\]
By assumption we obtain $f'^*T_{p_Y'}$ is ample. Since $f^*T_{q_Y}$ and $f^*T_{p_Y}$ are ample, applying \cref{create twisting surface} we know that $\Sigma_Y$ and $\Sigma_U$ are both very twisting scrolls. Moreover, by the right Cartesian square we have 
\[
\Sigma_U=
\mathbb P^1\times_{M_{0,U}}M_{1,U}\simeq
\mathbb P^1\times_{M_{0,U}}
(
M_{0,U}\times_{M_{0,Y}}M_{1,Y}
)=\Sigma_Y.
\]
They have same class because $\mathcal O_X(1)|_{U_Y}\simeq p^*\mathcal O_Y(1)$.
\end{proof}

\begin{proposition}\label{weight ker}
 Let $l$ be the standard
Schubert line $l=\overline{U_{-{\alpha_Y}}\cdot o}$ on $Y$ where $o=eP_Y$.  By \cref{N res}  we write  $
N|_{l} \simeq \mathcal O_{\mathbb P^1}(1)^{\oplus a} \oplus
\mathcal O_{\mathbb P^1}^{\oplus b}.$ Let $\lambda_1,\ldots,\lambda_a$
be the $T$-weights at $eP_Y$ corresponding to the
$\mathcal O_{\mathbb P^1}(1)$-summands. Then as a $T$-representation we have
\[
(\ker\phi)_{(l,o)}
\simeq
\bigoplus_{j=1}^a
\mathbb C_{\lambda_j+\alpha_Y}.
\]
\end{proposition}

\begin{proof}
By definition of $\phi$,
\[
(\ker\phi)_{(l,o)}
=
\ker\left(
H^0(l,N|_{l})
\rightarrow
N_{o}
\right)=H^0\bigl(
l,N|_{l}(-o)
\bigr).
\]
By \cite{FW04}, Lemma 2.1, if the fiber weight at $o$ of an
$\mathcal O(1)$-summand is $\lambda_j$, then its space of sections
vanishing at $o$ has weight $\lambda_j+\alpha_Y.$
Hence
\[
(\ker\phi)_{(l,o)}
\simeq
\bigoplus_{j=1}^a
\mathbb C_{\lambda_j+\alpha_Y}.
\]

\end{proof}

\begin{theorem}
If $X$ is of type $(B_m,P_{m-1},P_m),m\ge 3, (C_m,P_k,P_{k-1}),2\le k<m$ or $(F_4,P_2,P_3)$, then it has a very twisting scroll $\mathbb P^1\times \mathbb P^1$ of class $(1,d)$ for each sufficiently large $d.$
\end{theorem}

\begin{proof}
By \cref{very twisting scrolls on G/P_i} we know that a strictly dominant coweight   $\rho^\vee$ gives a rational curve $f:\mathbb P^1\rightarrow M_{1,Y}$ such that both $f^*T_{p_Y}$ and $f^*T_{q_Y}$ are ample. To apply \cref{very twisting nonhomogeneous} we need to give a strictly dominant coweight such that $f^*\ker \phi$ is also ample. Put $
\rho_0^\vee:=\sum_j^r\omega_j^\vee$ where $r$ is the rank of $X_*(T)$. Applying \cref{weight ker} we  obtain a table

\centering
\[
\begin{array}{c|c|c|c}
Y
&
\lambda\in \wt(\ker\phi)_{(l,o)}
&
(\rho_1^\vee,\rho_2^\vee)
&
(p_1,p_2)
\\ \hline

B_m/P_{m-1}
&
\omega_{m-1}-\omega_m-\omega_{m-2}
&
\left(
\rho_0^\vee,\,
\rho_0^\vee+\omega_1^\vee
\right)
&
\left(
m^2+m-3,\,
m^2+m-1
\right)

\\[4mm]

B_3/P_1
&
\begin{array}{c}
\omega_1+\omega_3-\omega_2,\\
\omega_1-\omega_3
\end{array}
&
\text{no solution}
&
--

\\[5mm]

C_m/P_k,\quad 2\le k<m
&
\omega_k-\omega_{k+1}
&
\begin{cases}
(\rho_0^\vee,\rho_0^\vee+\omega_1^\vee),&k\ \mathrm{even},\\
(\rho_0^\vee,\rho_0^\vee+\omega_m^\vee),&k\ \mathrm{odd}
\end{cases}
&
\begin{cases}
(P,P+2),&k\ \mathrm{even},\\
(P,P+k),&k\ \mathrm{odd},
\end{cases}

\\[-1mm]
&&
&
P=k(2m-k)-1
\\[4mm]

C_m/P_m
&
\omega_m-\omega_{m-1}
&
\text{no solution}
&
--
\\[5mm]

F_4/P_2
&
-\omega_1+\omega_2-\omega_3
&
\left(
\rho_0^\vee,\,
\rho_0^\vee+\omega_1^\vee
\right)
&
(41,47)
\\[4mm]

G_2/P_2
&
\omega_2-2\omega_1
&
\text{no coprime pair}
&
--
\end{array}
\]

Here $\rho^\vee_1,\rho^\vee_2$ are coweights such that $f^*T_{p_Y},f^*T_{q_Y}$ and $f^*\ker\phi$ are all ample. And they give very twisting scrolls on $X$ of class $(1,p_1)$ and $(1,p_2)$ where $p_1$ and $p_2$ are coprime. By \cref{basic properties of twisting surfaces}, part 3, if $X$ is of type $(B_m,P_{m-1},P_m),m\ge 3, (C_m,P_k,P_{k-1}),2\le k<m$ or $(F_4,P_2,P_3)$ then it has a very twisting scroll $\mathbb P^1\times \mathbb P^1$ of class $(1,d)$ for each sufficiently large $d.$

\end{proof}

\bigskip
{\small
\noindent
\'Ecole Polytechnique, Centre de Math\'ematiques Laurent Schwartz,
91128 Palaiseau Cedex, France\\
\href{mailto:junhui.zhu@polytechnique.edu}{junhui.zhu@polytechnique.edu}
}
\end{document}